\documentclass[preprint,12pt]{elsarticle}
\usepackage[T1]{fontenc}
\usepackage{lmodern}
\usepackage{amsmath,amssymb,amsthm,mathtools}
\usepackage{microtype}
\usepackage{hyperref}
\usepackage{fullpage}
\usepackage{xcolor}
\usepackage{orcidlink}
\hypersetup{hidelinks,pdftitle={Sharp asymptotics for the arithmetic complexity
of Erd\H{o}s matrices},pdfauthor={Sarishti Singh, Javad Mashreghi and Frederic Morneau-Guerin},pdfsubject={Arithmetic complexity of Erdos matrices},pdfkeywords={Erdos matrix, doubly stochastic matrix, arithmetic complexity, starlike tree, spanning tree, permutation order}}
\biboptions{numbers,sort&compress}

\newtheorem{theorem}{Theorem}[section]
\newtheorem{lemma}[theorem]{Lemma}
\newtheorem{proposition}[theorem]{Proposition}
\newtheorem{corollary}[theorem]{Corollary}
\newtheorem{remark}[theorem]{Remark}
\newcommand{\lcd}{\operatorname{lcd}}
\newcommand{\ones}{\mathbf{1}}
\newcommand{\adj}{\operatorname{adj}}
\newcommand{\maxtrace}{\operatorname{maxtrace}}
\newcommand{\calD}{\mathcal{D}}

\begin{document}
\begin{frontmatter}
\title{Sharp asymptotics for the arithmetic complexity
of Erd\H{o}s matrices}

\author{Sarishti Singh \orcidlink{0000-0001-6536-6327} $^{a,b}$, Javad Mashreghi \orcidlink{0000-0002-7969-9576} $^{a}$, Frédéric Morneau-Guérin \orcidlink{0000-0001-7610-4648} $^{b, *}$ \\ 
$^{a}$ Département de mathématiques et de statistique, Université Laval, G1V 0A6, QC, Canada
\\ $^{b}$ Département Éducation, Université TÉLUQ, Québec, G1K 9H6, QC, Canada}

\cortext[cor1]{Corresponding author: Frédéric Morneau-Guérin \\ E-mail addresses:  sarishtisingh2510@gmail.com (Sarishti Singh), javad.mashreghi@mat.ulaval.ca (Javad Mashreghi), frederic.morneau-guerin@teluq.ca   (Frédéric Morneau-Guérin). }

\begin{abstract}
A doubly stochastic matrix $E$ is called an Erd\H{o}s matrix if its
squared Frobenius norm equals its maximal diagonal sum
$\max\limits_\sigma\sum\limits_i E_{i,\sigma(i)}$.
In each dimension there are finitely many such matrices, all with
rational entries. Let $\lcd(E)$ denote the least common denominator
of its entries, and let $D_n$ and $D_n^{\mathrm{ind}}$ denote its
maximum among Erd\H{o}s matrices of order $n$ and their
indecomposable subclass, respectively. For every $n\ge8$, we prove
\[
e^{-4-10/n}\,n^{2n-2}\le D_n^{\mathrm{ind}}\le D_n
\le n^{2n-2}\left(1-\frac1n\right)^{4n-6}
\le e^{-4+5/n}\,n^{2n-2}.
\]
Consequently $D_n^{\mathrm{ind}}\sim D_n\sim e^{-4}\,n^{2n-2}$.
Every maximizer is indecomposable in this range, so both maxima coincide.
For $n\ge22$, every maximizing matrix has denominator equal to the
number of spanning trees of its support graph and has either $2n-3$
or $2n-2$ zero entries. We also show that
$\limsup_{n\to\infty}n\bigl(e^{4}D_n/n^{2n-2}-1\bigr)=2$.
The lower bound uses indecomposable matrices whose zero positions
form bipartite starlike trees with three branches.
The upper bound relies on a spanning-tree determinant
indexed by the zero positions. Let $\mathcal{D}(N)$ count distinct
denominators arising in orders at most $N$. We show that
$\mathcal{D}(N)$ is at least the number of element orders in the
symmetric group $S_N$.
A further family of indecomposable Erd\H{o}s matrices, combined
with the distribution of fractional parts of square roots of primes,
yields the stronger estimate
\[
\liminf_{N\to\infty}
\frac{\log\bigl(\mathcal{D}(N)\bigr)}{N^{2/3}/\bigl(\log(N)\bigr)^{1/3}}
\ge \frac{3\log(2)}{2^{2/3}}.
\]
\end{abstract}

\end{frontmatter}

\section{Introduction}
Let $\Omega_n$ denote the Birkhoff polytope of $n\times n$
doubly stochastic matrices. Marcus and Ree \cite{MarcusRee} proved
that
\[
\|E\|_{\mathrm F}^{2}\le\maxtrace(E):=
\max_{\sigma\in S_n}\sum_{i=1}^{n}E_{i,\sigma(i)}
\qquad(E\in\Omega_n).
\]
Following Tripathi \cite{Tripathi}, we call a doubly stochastic
matrix an \emph{Erd\H{o}s matrix} if equality holds. Tripathi proved
that there are only finitely many such matrices in each dimension;
their entries are rational. We write $\lcd(E)$ for the least positive
integer $q$ such that $qE$ has integer entries, and define
\[
D_n=\max_{\substack{E\in\Omega_n\\E\text{ Erd\H{o}s}}}\lcd(E),
\qquad
D_n^{\mathrm{ind}}=\max_{\substack{E\in\Omega_n\\E\text{ Erd\H{o}s}\\E\text{ indecomposable}}}\lcd(E).
\]
The latter notion excludes matrices that become a nontrivial direct
sum after independent row and column permutations.

The equality problem has also been studied in small dimensions:
Bouthat, Mashreghi and Morneau-Gu\'erin \cite{BouthatEtAl} gave a
complete classification in dimension three, and Kushwaha and Tripathi
\cite{KushwahaTripathi} subsequently classified the dimension-four
case. These investigations provide context for the structural and
arithmetic questions considered here.

Karmakar, Krishna, Pal and Krishna Teja \cite{KarmakarEtAl} observed
that surprisingly large denominators already occur in small dimensions
and asked how the denominator sequence $D_n$ grows. In earlier work
\cite{SinghMorneau}, two of the present authors obtained the first general bounds,
\[
\exp\Bigl(c_0\sqrt{n\log(n)}\Bigr)\le D_n\le n^{2n}
\]
for an absolute constant $c_0>0$, and asked for the true growth of
$\log(D_n)$ and of its indecomposable analogue
\cite[Section~6, Questions~1 and~3]{SinghMorneau}. The present paper
determines $D_n$ and $D_n^{\mathrm{ind}}$ asymptotically. More precisely, we prove the
following theorem.

\begin{theorem}\label{thm:main}
For every integer $n\ge8$,
\begin{equation}\label{eq:main}
e^{-4-10/n}\,n^{2n-2}
\le D_n^{\mathrm{ind}}\le D_n
\le n^{2n-2}\left(1-\frac1n\right)^{4n-6}
\le e^{-4+5/n}\,n^{2n-2}.
\end{equation}
Consequently,
\begin{equation}\label{eq:asymptotic}
D_n^{\mathrm{ind}}\sim D_n\sim e^{-4}\,n^{2n-2}\qquad(n\to\infty).
\end{equation}
\end{theorem}

\begin{corollary}\label{cor:ind}
For every $n\ge8$, every $n\times n$ Erd\H{o}s matrix $E$ with
$\lcd(E)=D_n$ is indecomposable. In particular
$D_n=D_n^{\mathrm{ind}}$.
\end{corollary}

\begin{corollary}\label{cor:tau}
Let $n\ge22$, and let $E$ be an $n\times n$ Erd\H{o}s matrix with
$\lcd(E)=D_n$. Let $m$ be the number of zero entries of $E$. Then
$\lcd(E)$ is equal to the number of spanning trees of the bipartite
support graph of $E$, and $m$ is either $2n-3$ or $2n-2$. Moreover
$m=2n-3$ whenever a case of Table~\ref{tab:rows} with $c=3$ applies to
$n$. This happens, for instance, when $30$ divides $n$.
\end{corollary}

For the orders $n$ to which a case with $c=3$ applies, we also obtain the
next term of the asymptotic expansion, namely
$D_n=e^{-4}n^{2n-2}\bigl(1+2/n+O(n^{-2})\bigr)$. See
Proposition~\ref{prop:second}.

\begin{remark}[Small dimensions]\label{rem:small-dimensions}
The two upper bounds in \eqref{eq:main} are valid for every $n\ge3$
by Proposition~\ref{prop:upper}. The general construction assumes $n\ge8$. In orders $3$ and $4$ the
same lower bound follows directly. For $n=3$ its left-hand side is less
than $1$. For $n=4$ its left-hand side is less than $7$, while
Proposition~\ref{prop:quadraticfamily} provides an indecomposable
Erd\H{o}s matrix with denominator $11$. We do not treat $n=5,6,7$.
Finally,
$D_1=D_1^{\mathrm{ind}}=1$ and
$D_2=D_2^{\mathrm{ind}}=2$.
\end{remark}

Thus the earlier upper bound $n^{2n}$ exceeds the true maximum by a
factor asymptotic to $e^{4}n^{2}$, and this remains so if the matrices
are required to be indecomposable.

The choice of the matrices is guided by the upper bound. Suppose that an
indecomposable Erd\H{o}s matrix has $m$ zero entries.
Section~\ref{sec:upper} gives two upper bounds for its denominator. One
increases with $m$ and the other decreases, and they agree at $m=2n-3$.
This suggests looking for matrices with about $2n$ zero entries. The lower-bound mechanism is quite
different from the block-diagonal constructions behind the earlier lower
bound, in which the denominator is a least common multiple of the
pairwise coprime denominators of many small blocks. The zero
positions, read as edges between rows and columns, form a starlike tree with three branches, and a Chebyshev-type recurrence
produces a large determinant. A Cassini-type identity shows that the
possible cancellation in the denominator divides the value of a fixed
polynomial in $n$. Congruence conditions modulo $2$, $3$, $5$ and $7$
then select, for each $n$, a tree for which this cancellation is as
small as possible. The denominator is then equal to the number of
spanning trees of the support graph. We then express the number of spanning trees of the support graph as a
determinant indexed by the zero positions. This gives an upper bound,
valid for all Erd\H{o}s matrices, which sharpens the bound $n^{2n}$ of
\cite{SinghMorneau}.

The proofs rest on the following structural results.
Karmakar, Krishna, Pal and Krishna Teja \cite{KarmakarEtAl} also showed
that Erd\H{o}s matrices have restricted constant diagonal sums (RCDS)\footnote{We use the original terminology of Brualdi and Dahl
\cite{BrualdiDahl}. The variant ``restricted common diagonal sums''
appears in \cite{KarmakarEtAl} and was adopted in
\cite{SinghMorneau,Morneau}. Both expressions denote the same property.},
that is, the sum of the entries selected by a permutation avoiding the
zero entries does not depend on the permutation.
Brualdi and Dahl \cite[Theorem~2.1]{BrualdiDahl} established that an
indecomposable RCDS matrix admits additive potentials $u,v$ with
$E_{ij}=u_i+v_j$ on its support. Morneau-Gu\'erin
\cite{Morneau} subsequently proved a pointwise nonnegativity
criterion for such potentials. These results form the structural
background for the constructions below.

Spanning-tree formulas for complements of bipartite graphs have
also been investigated independently in graph theory, for example by
Gong, Yan and Li \cite{GongYanLi}. Our use of the complementary
pattern is arithmetic: it provides an integer multiple of the denominator and,
combined with a dense-support construction, leads to an asymptotic
formula.

Section~\ref{sec:counting} relates distinct denominators to
permutation orders, and Section~\ref{sec:quadcount} uses a second,
elementary matrix construction and a classical prime-distribution
theorem to give a stronger counting lower bound. These results concern Question~2 of \cite[Section~6]{SinghMorneau}. They
show that the bound $\mathcal D(N)\ge c\sqrt{N/\log(N)}$ of
\cite{SinghMorneau} is far from the true order of growth of the number
$\mathcal D(N)$ of distinct denominators in orders at most $N$. The true
growth of $\mathcal D(N)$ remains open.

\section{Starlike zero patterns and the associated matrices}\label{sec:trees}
The lower bound in Theorem~\ref{thm:main} comes from explicit matrices.
We prescribe the zero pattern $F$, and we choose it so that its
positions are the edges of a starlike tree with three branches. This
section constructs an Erd\H{o}s matrix
$E$ with zero set $F$ and writes its entries as fractions with a common
denominator $h$. Sections~\ref{sec:certificate} and~\ref{sec:congruences}
bound, for a suitable tree, what cancels in these fractions. Together
with the spanning-tree divisibility of Section~\ref{sec:upper}, these
bounds determine the cancellation exactly in Section~\ref{sec:main},
where the proof of Theorem~\ref{thm:main} is completed.

Throughout Sections~\ref{sec:trees}--\ref{sec:congruences} we fix an
integer $n\ge8$ and put $a=n-2$.
The only exception is Section~\ref{sec:certificate} together with
Lemma~\ref{lem:residues}, where $a$ is an indeterminate. The integer
case is recovered there by setting $a=n-2$.

\subsection{Starlike trees}
A tree is \emph{starlike} if exactly one of its vertices has degree
greater than two. This vertex is the \emph{central vertex}, and the
paths from it to the leaves are the \emph{branches}. The \emph{length} of
a branch is its number of edges. We use starlike trees with three
branches, of lengths $r$, $s$ and $L$. The first two branches are
short, with
\[
(r,s)\in\{(1,2),\,(1,3),\,(2,3),\,(2,4)\},
\]
and the third branch is long. The tree has $m=r+s+L$ edges. We write
\begin{equation}\label{eq:mL}
m=2n-c\quad\text{with }c\in\{2,3\},\qquad\text{so that}\qquad L=2n-c-r-s .
\end{equation}
Only the six combinations listed in Table~\ref{tab:rows} will be used.
We say that a case of this table \emph{applies to $n$} when $n$ has the
stated parity and avoids the listed residues. We refer to a case by the
symbol $(r,s;c)$. The conditions in the table play no role before
Section~\ref{sec:congruences}. In all six cases $L\ge8$; only $L\ge2$ will be needed.

\begin{table}[ht]
\centering
\begin{tabular}{ccccccc}
\hline
branches&&&parity&\multicolumn{3}{c}{excluded residue of $n$}\\
$(r,s)$&$c$&$L$&of $n$&mod $3$&mod $5$&mod $7$\\
\hline

$(1,2)$&$2$&$2n-5$&any&$0$&$1$&--\\
$(1,2)$&$3$&$2n-6$&even&$2$&$4$&--\\
$(1,3)$&$2$&$2n-6$&any&$2$&$3$&$1$\\
$(2,3)$&$2$&$2n-7$&any&$2$&$2$&$5$\\
$(2,3)$&$3$&$2n-8$&any&$1$&$0$&$2$\\
$(2,4)$&$2$&$2n-8$&any&$0$&$0$&$4$\\
\hline
\end{tabular}
\caption{The six families of starlike trees, with $m=2n-c$ edges.}
\label{tab:rows}
\end{table}

A tree is a bipartite graph. The colour class of the central vertex has
$1+\lfloor r/2\rfloor+\lfloor s/2\rfloor+\lfloor L/2\rfloor$ vertices,
and the other class has
$\lceil r/2\rceil+\lceil s/2\rceil+\lceil L/2\rceil$ vertices. In the
six cases of Table~\ref{tab:rows} these two numbers are as follows.
\begin{equation}\label{eq:classes}
\begin{array}{c|cc}
c&2&3\\\hline
\text{sizes of the two classes}&n,\ n-1\text{ in some order}&n-1,\ n-1
\end{array}
\end{equation}
In particular, neither class has more than $n$ vertices.

\subsection{The zero pattern}
For a set $F$ of positions of an $n\times n$ array, let $G_F$ be the
bipartite graph whose vertices are the $n$ rows and the $n$ columns,
with one edge joining row $i$ and column $j$ for each $(i,j)\in F$. By
\eqref{eq:classes}, we can choose $F$ so that $G_F$ consists of the
starlike tree above and of $c-1$ isolated vertices. We fix such a set
$F$. It has $m$ elements, and it will be the zero pattern of the matrix
$E$. As usual, a \emph{line} of a matrix is a row or a column. Two
positions of $F$ lie on a common line exactly when the corresponding
edges of $G_F$ share a vertex. The line of the central vertex contains
three positions of $F$, and every other line contains at most two. If
$c=3$, the two isolated vertices are a row and a column, by
\eqref{eq:classes}. This row and this column contain no position of $F$.

For example, let $n=8$, $(r,s)=(1,2)$ and $c=2$. Then $m=14$ and
$L=11$, and we may take the positions marked $0$ below.
\[
\begin{pmatrix}
0&*&*&*&*&*&*&*\\
0&0&*&*&*&*&*&*\\
0&*&0&*&*&*&*&*\\
*&*&0&0&*&*&*&*\\
*&*&*&0&0&*&*&*\\
*&*&*&*&0&0&*&*\\
*&*&*&*&*&0&0&*\\
*&*&*&*&*&*&0&*
\end{pmatrix}
\]
Here the central vertex is the first column. The branch of length $1$
is the position $(1,1)$, and the branch of length $2$ consists of
$(2,1)$ and $(2,2)$. The long branch starts at $(3,1)$ and ends at
$(8,7)$. The last column is an isolated vertex of $G_F$, in agreement
with \eqref{eq:classes}.

\subsection{\texorpdfstring{The matrix $K$}{The matrix K}}
Let $N$ be the vertex--edge incidence matrix of $G_F$. It has $2n$ rows
and $m$ columns, and its entries are $0$ and $1$. Put
\begin{equation}\label{eq:K}
K=nI_m-N^\top N .
\end{equation}
The rows and columns of $K$ are indexed by $F$.
It is the matrix $K_F$ of Lemma~\ref{lem:missing}, and the integer $h$
defined below is the integer $h_F$ of that lemma.
Section~\ref{sec:upper} explains where the formulas of the present
section come from.

Three graphs are attached to $F$, and it is useful to keep them apart.
The positions of $F$ are the edges of $G_F$. They are the vertices of
the line graph $H$ introduced below. They are also the edges of
$K_{n,n}$ that are missing from the support graph of the matrix $E$. Recall that
$N^\top N=2I_m+A_H$, where $H$ is the line graph of $G_F$ and $A_H$ is
its adjacency matrix. Two positions of $F$ are adjacent in $H$ when they
lie on a common line. Thus
\[
K=aI_m-A_H,
\]
and $\det K$ is the value at $a$ of the characteristic polynomial of
$H$. The graph $H$ is connected, it has $m$ vertices and $m$ edges, and
its maximum degree is three. The
eigenvalues of $A_H$ are therefore at most $3$ in absolute value. Since
$a\ge6$, the matrix $K$ is positive definite. Moreover
$K^{-1}=a^{-1}\sum_{k\ge0}(A_H/a)^k$, and all entries of $K^{-1}$ are
positive because $H$ is connected. Write
\begin{equation}\label{eq:dw}
d=\det K,\qquad
w=\adj(K)\ones,\qquad
h=nd+\ones^\top w .
\end{equation}
These are integers, and $w=dK^{-1}\ones$. Hence $d>0$ and $w_e>0$ for
every $e\in F$. In other words, $w$ is the solution of the linear system
$Kw=d\ones$. The vector $Nw$ has one entry for each line. We write $R_i$
for its entry at row $i$ and $C_j$ for its entry at column $j$. Thus
$R_i$ and $C_j$ are the sums of $w_e$ over the positions $e$ of $F$ in
row $i$ and in column $j$, respectively. By \eqref{eq:K}, the system
$Kw=d\ones$ reads $nw-N^\top(Nw)=d\ones$. Its equation of index
$e=(i,j)$ is $nw_e-R_i-C_j=d$. That is,
\begin{equation}\label{eq:zeroidentity}
d+R_i+C_j=nw_{(i,j)}\qquad \bigl((i,j)\in F\bigr).
\end{equation}

\subsection{The Erd\H{o}s matrix}
The matrix of the next lemma is the one we are looking for. Outside $F$
its entries are given by the left-hand side of
\eqref{eq:zeroidentity}, divided by $h$.

\begin{lemma}\label{lem:erdos}
The $n\times n$ matrix $E$ defined by
\begin{equation}\label{eq:E}
E_{ij}=\begin{cases}
(d+R_i+C_j)/h,&(i,j)\notin F,\\
0,&(i,j)\in F
\end{cases}
\end{equation}
is an indecomposable Erd\H{o}s matrix, and $hE$ has integer entries.
\end{lemma}
\begin{proof}
The entries outside $F$ are positive, and $hE$ is an integer matrix.

\emph{Row and column sums.} Fix a row $i$. The sum of $d+R_i+C_j$ over
all columns $j$ is $nd+nR_i+\ones^\top w$. The row sum of $hE$ is
obtained by removing the terms with $(i,j)\in F$. By
\eqref{eq:zeroidentity} these terms are the numbers $nw_{(i,j)}$, and
their sum is $nR_i$. The row sum of $hE$ is therefore
$nd+\ones^\top w=h$. The same holds for columns, so $E$ is doubly
stochastic.

\emph{Indecomposability.} Two rows contain at most five positions
of $F$. Since $n\ge8$, for any two rows there is a column that meets
both of them outside $F$. For any two columns there is such a row.
Hence the support graph is connected, and $E$ is indecomposable.

\emph{The Erd\H{o}s property.} The argument is the sufficiency half of \cite[Theorem~3.1]{Morneau}. We include it because it
is short. Put $u_i=(d+R_i)/h$ and
$v_j=C_j/h$. Then $E_{ij}=u_i+v_j$ outside $F$. On $F$ we have
$E_{ij}=0$ and $u_i+v_j=nw_{(i,j)}/h>0$, by \eqref{eq:zeroidentity}.
Hence $E_{ij}\le u_i+v_j$ for all $i$ and $j$. Every permutation
$\sigma$ therefore satisfies
$\sum_iE_{i,\sigma(i)}\le\sum_iu_i+\sum_jv_j$, with equality when
$\sigma$ avoids $F$. Such a permutation exists by the Birkhoff--von
Neumann theorem. So the maximal diagonal sum of $E$ is
$\sum_iu_i+\sum_jv_j$. On the other hand, $E_{ij}^2=E_{ij}(u_i+v_j)$
for all $i$ and $j$. Since the row and column sums of $E$ are equal to
$1$,
\[
\|E\|_{\mathrm F}^2=\sum_{i,j}E_{ij}(u_i+v_j)=\sum_iu_i+\sum_jv_j .
\]
Thus $\|E\|_{\mathrm F}^2$ is the maximal diagonal sum, and $E$ is an
Erd\H{o}s matrix.
\end{proof}

\subsection{Cancellation}
By Lemma~\ref{lem:erdos}, the integer $h$ is a common denominator of
the entries of $E$. It need not be the least one. The quotient
$g=h/\lcd(E)$ is the factor that cancels, and our aim is to show that
it is small. The next lemma reduces this to a statement on the vector
$w$ alone.

\begin{lemma}\label{lem:gcd}
Let $q_0$ be the greatest common divisor of the integers $w_e$ with
$e\in F$, and put $g=h/\lcd(E)$. Then $q_0$ divides $d$, and $g$ divides
$nq_0$. If $c=3$, then $g=q_0$.
\end{lemma}
\begin{proof}
By \eqref{eq:zeroidentity}, $d=nw_e-R_i-C_j$ for every $e=(i,j)$ in $F$.
The right-hand side is a combination of coordinates of $w$, so $q_0$
divides $d$.

The integer $g$ is the greatest common divisor of $h$ and of the
numerators $d+R_i+C_j$ with $(i,j)\notin F$. For two rows $i$ and $k$,
choose a column that meets both of them outside $F$. Subtracting the
two numerators shows that $g$ divides $R_i-R_k$. Similarly $g$ divides
$C_j-C_\ell$ for all columns $j$ and $\ell$. So the residue of
$d+R_i+C_j$ modulo $g$ does not depend on $(i,j)$, and it is zero
outside $F$. Hence $g$ divides $d+R_i+C_j$ also when $(i,j)\in F$. By
\eqref{eq:zeroidentity}, $g$ divides $nw_e$ for every $e\in F$, and
therefore $g$ divides $nq_0$.

Let now $c=3$, and let row $i_0$ and column $j_0$ contain no position
of $F$. Then $R_{i_0}=C_{j_0}=0$, and the numerators at $(i_0,j_0)$,
$(i,j_0)$ and $(i_0,j)$ are $d$, $d+R_i$ and $d+C_j$. So $g$ divides
$d$, every $R_i$ and every $C_j$. We now remove the positions of $F$
one at a time. A tree has a leaf, that is, a line that contains exactly
one position $e$ of $F$. The sum of this line is $w_e$, so $g$
divides $w_e$. Remove $e$ from $F$, and subtract $w_e$ from the sum of
the other line through $e$. The remaining positions form a forest whose
line sums are still divisible by $g$. A forest with at least one edge
has a leaf, so the step can be repeated until no position is left. Thus
$g$ divides every $w_e$, that is, $g$ divides $q_0$. Conversely, $q_0$
divides $d$ and every $w_e$. It therefore divides $h$ and all the
numerators, so $q_0$ divides $g$.
\end{proof}

The spanning-tree identity of Section~\ref{sec:upper} will show that
$n^{3-c}$ divides $g$. The task of the next two sections is to bound
$q_0$ for a suitable tree. By Lemma~\ref{lem:gcd}, this will give the
reverse divisibility, and hence $g=n^{3-c}$, in Section~\ref{sec:main}.

\section{The determinant and the coordinate at a pendant vertex}\label{sec:certificate}
By Lemma~\ref{lem:gcd}, the cancellation is controlled by the greatest
common divisor $q_0$ of the coordinates of $w$. The aim of this section
is Lemma~\ref{lem:certificate}. It states that $q_0$ divides the value
of a fixed polynomial in $a$, which depends on the two short branches
but not on the length $L$ of the long branch.

The proof has four steps.
\begin{enumerate}
\item[\textup{1.}] The determinant $d$ satisfies a three-term recurrence
along the long branch (Lemma~\ref{lem:detrec}).
\item[\textup{2.}] The coordinate of $w$ at the end of the long branch
is a sum of determinants of the same kind (Lemma~\ref{lem:lastrow}).
It can also be written with two consecutive terms of the recurrence
only (Lemma~\ref{lem:wm}).
\item[\textup{3.}] A quadratic expression in two consecutive terms of
the recurrence is the same at every step (Lemma~\ref{lem:invariant}).
\item[\textup{4.}] The integer $q_0$ divides $d$ and this coordinate
of $w$. Steps 2 and 3 turn these two facts into a statement that does
not involve $L$.
\end{enumerate}

\subsection{Setting}
In this section the tree is fixed, and $a$ is an indeterminate. We put
$K=aI_m-A_H$, $d=\det K$ and $w=\adj(K)\ones$. The entries of $K$ and
of $w$ and the determinant $d$ are polynomials in $a$ with integer
coefficients. At $a=n-2$ they are the objects of
Section~\ref{sec:trees}.

\begin{figure}[ht]
\centering
\setlength{\unitlength}{1mm}
\begin{picture}(110,27)
\put(5,20){\circle*{1.5}}\put(5,23){\makebox(0,0)[b]{$e_1$}}
\put(5,20){\line(1,0){10}}\put(20,20){\makebox(0,0){$\cdots$}}
\put(25,20){\line(1,0){15}}
\put(40,20){\circle*{1.5}}\put(40,23){\makebox(0,0)[b]{$e_r$}}
\put(40,20){\line(1,0){20}}
\put(60,20){\circle*{1.5}}\put(60,23){\makebox(0,0)[b]{$e_{r+1}$}}
\put(60,20){\line(1,0){15}}\put(80,20){\makebox(0,0){$\cdots$}}
\put(85,20){\line(1,0){10}}
\put(95,20){\circle*{1.5}}\put(95,23){\makebox(0,0)[b]{$e_{r+s}$}}
\put(40,20){\line(1,-1){10}}\put(60,20){\line(-1,-1){10}}
\put(50,10){\circle*{1.5}}\put(50,6){\makebox(0,0)[t]{$e_{r+s+1}$}}
\put(50,10){\line(1,0){20}}
\put(70,10){\circle*{1.5}}\put(70,6){\makebox(0,0)[t]{$e_{r+s+2}$}}
\put(70,10){\line(1,0){10}}\put(85,10){\makebox(0,0){$\cdots$}}
\put(90,10){\line(1,0){10}}
\put(100,10){\circle*{1.5}}\put(100,6){\makebox(0,0)[t]{$e_m$}}
\end{picture}
\caption{The graph $H$. The upper path comes from the two short
branches, and the lower path comes from the long branch. If $r=1$, the
vertices $e_1$ and $e_r$ coincide.}
\label{fig:H}
\end{figure}
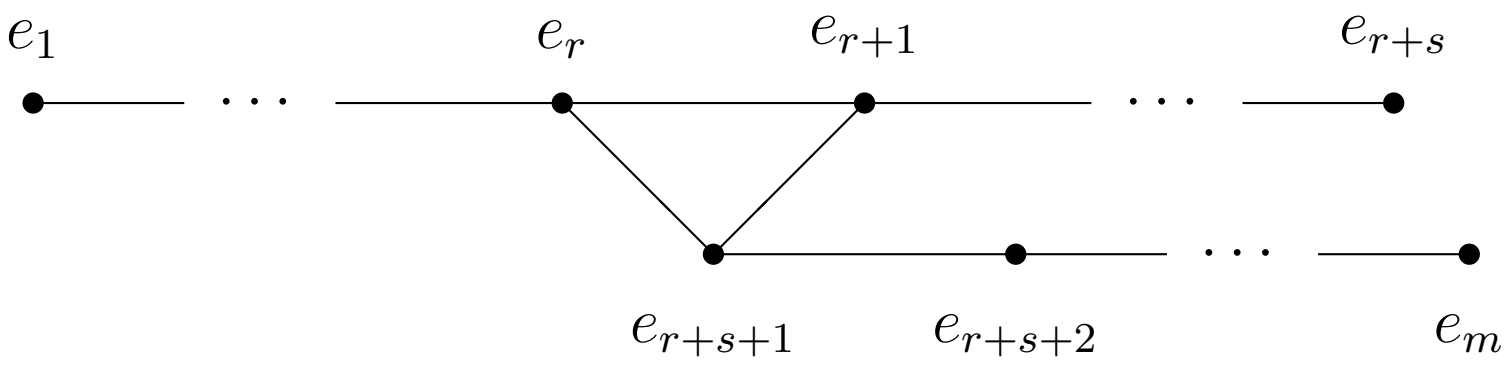

List the positions of $F$ as $e_1,\dots,e_m$ in the following way. The
positions $e_1,\dots,e_{r+s}$ are those of the two short branches. They
are listed along the path that runs from the end of the branch of
length $r$, through the central vertex, to the end of the branch of
length $s$. The positions $e_{r+s+1},\dots,e_m$ are those of the long
branch, listed from the central vertex outwards. The graph $H$ is shown
in Figure~\ref{fig:H}. It consists of the two paths
$e_1,\dots,e_{r+s}$ and $e_{r+s+1},\dots,e_m$, together with two more
edges, which join $e_{r+s+1}$ to $e_r$ and to $e_{r+1}$. Indeed, $e_r$,
$e_{r+1}$ and $e_{r+s+1}$ are the three positions on the line of the
central vertex. The position $e_m$ is a pendant vertex of $H$. We write
$w_k$ for the coordinate of $w$ at $e_k$.

In the example of Section~\ref{sec:trees} we have $e_1=(1,1)$,
$e_2=(2,1)$, $e_3=(2,2)$ and $e_4=(3,1)$, and the last position is
$e_{14}=(8,7)$.

\subsection{Paths and Chebyshev polynomials}
Define polynomials $P_k$ and $\Phi_k$ by
\begin{equation}\label{eq:cont}
P_0=0,\quad P_1=1,\quad
P_{k+1}=aP_k-P_{k-1}\quad(k\ge1),
\qquad \Phi_k=P_{k+1}+P_k\quad(k\ge0).
\end{equation}
Thus $P_2=a$, $P_3=a^2-1$, $P_4=a^3-2a$, and
\begin{equation}\label{eq:Phi}
\Phi_1=a+1,\qquad\Phi_2=a^2+a-1,\qquad
\Phi_3=a^3+a^2-2a-1,\qquad \Phi_4=(a+1)\,\Psi,
\end{equation}
where $\Psi=a^3-3a+1$. Up to a change of variable, these are Chebyshev
polynomials. Indeed $P_{k+1}(a)=U_k(a/2)$ and $\Phi_k(a)=W_k(a/2)$,
where $U_k$ and $W_k$ are the Chebyshev polynomials of the second and
of the fourth kind \cite[Section~1.2]{MasonHandscomb}.

For $k\ge1$ let $B_k$ be the $k\times k$ tridiagonal matrix with
diagonal entries $a$ and with entries $-1$ next to the diagonal. It is
equal to $aI_k$ minus the adjacency matrix of the path with $k$
vertices. We adopt the convention $\det B_0=1$. Expanding along the last row gives
$\det B_{k+1}=a\det B_k-\det B_{k-1}$, so that
\begin{equation}\label{eq:detB}
\det B_k=P_{k+1}.
\end{equation}
The adjugate is given by the classical formula
\begin{equation}\label{eq:adjT}
\adj(B_k)_{ij}=P_{\min(i,j)}\,P_{k+1-\max(i,j)}
\qquad(1\le i,j\le k),
\end{equation}
which can be checked by multiplying with $B_k$.

\subsection{\texorpdfstring{The block form of $K$}{The block form of K}}
By Figure~\ref{fig:H}, the matrix $K$ has the block form
\begin{equation}\label{eq:blockK}
K=\begin{pmatrix}B&-y\,\varepsilon_1^\top\\
-\varepsilon_1\,y^\top&B_L\end{pmatrix},
\qquad
B=B_{r+s},\qquad
y=\varepsilon_r+\varepsilon_{r+1}.
\end{equation}
Here $\varepsilon_1$ is the first standard basis vector of
$\mathbb R^L$, and $\varepsilon_r$, $\varepsilon_{r+1}$ are standard
basis vectors of $\mathbb R^{r+s}$. The block $B$ belongs to the upper
path of Figure~\ref{fig:H}, and the block $B_L$ belongs to the lower
path. The off-diagonal blocks record the two edges from $e_{r+s+1}$ to
$e_r$ and $e_{r+1}$. For the short branches $(1,2)$, for instance,
\[
B=\begin{pmatrix}a&-1&0\\-1&a&-1\\0&-1&a\end{pmatrix},
\qquad
y=\begin{pmatrix}1\\1\\0\end{pmatrix}.
\]
The block $B$ and the vector $y$ do not depend on $L$. We put
\begin{equation}\label{eq:coredata}
\Delta=\det B,\qquad
\Lambda=y^\top\adj(B)\,y .
\end{equation}
By \eqref{eq:detB} and \eqref{eq:adjT},
\begin{equation}\label{eq:DeltaUpsilon}
\Delta=P_{r+s+1},\qquad
\Lambda=P_r P_{s+1}+2P_r P_s+P_{r+1}P_s .
\end{equation}

\subsection{Step 1. The determinant}
For $0\le k\le L$, let $d_k$ be the determinant of the leading
principal submatrix of $K$ of order $r+s+k$. It is the determinant of
the matrix $K$ for the tree whose long branch has been shortened to
length $k$. In particular $d_0=\det B=\Delta$ and $d_L=d$.

\begin{lemma}\label{lem:detrec}
We have $d_1=a\Delta-\Lambda$ and $d_{k+1}=a\,d_k-d_{k-1}$ for $1\le k<L$.
Consequently
\begin{equation}\label{eq:dclosed}
d_k=\Delta P_{k+1}-\Lambda P_k\qquad(0\le k\le L).
\end{equation}
\end{lemma}
\begin{proof}
The submatrix of order $r+s+1$ is $B$ bordered by the column $-y$, the
row $-y^\top$ and the diagonal entry $a$. Its determinant is
$a\det B-y^\top\adj(B)\,y=a\Delta-\Lambda$. Let $1\le k<L$. In the submatrix
of order $r+s+k+1$, the last row has only two nonzero entries. They are
$a$ on the diagonal and $-1$ just before it. Expansion along this row
gives $d_{k+1}=a\,d_k-d_{k-1}$. The right-hand side of
\eqref{eq:dclosed} satisfies the same recurrence by \eqref{eq:cont}.
It is equal to $\Delta$ for $k=0$ and to $a\Delta-\Lambda$ for $k=1$. This
proves \eqref{eq:dclosed}.
\end{proof}

It is convenient to put $d_{-1}=\Lambda$. By Lemma~\ref{lem:detrec}, the
recurrence $d_{k+1}=a\,d_k-d_{k-1}$ then holds for $0\le k<L$.
For the short branches $(1,2)$, for instance, $d_0=a^3-2a$ and
$d_1=a^4-4a^2-2a+1$.

\subsection{\texorpdfstring{Step 2. The coordinate $w_m$}{Step 2. The coordinate wm}}
The coordinate $w_m$ is the sum of the entries of the last row of
$\adj(K)$. This row can be written down explicitly.

\begin{lemma}\label{lem:lastrow}
The last row of $\adj(K)$ is
\[
\bigl(y^\top\adj(B),\ d_0,\ d_1,\ \dots,\ d_{L-1}\bigr).
\]
In other words, its entry at $e_{r+s+k+1}$ is $d_k$ for $0\le k<L$, and
its first $r+s$ entries form the row vector $y^\top\adj(B)$.
Consequently
\begin{equation}\label{eq:wmsum}
w_m=y^\top\adj(B)\ones+\sum_{k=0}^{L-1}d_k .
\end{equation}
\end{lemma}
\begin{proof}
Let $x$ be the row vector in the statement. We compute $xK$ with the
block form \eqref{eq:blockK}.
\begin{itemize}
\item In the first $r+s$ coordinates the result is
$y^\top\adj(B)B-d_0\,y^\top$. This is zero, because
$\adj(B)B=\Delta I_{r+s}$ and $d_0=\Delta$.
\item In the coordinate of $e_{r+s+1}$ it is $-\Lambda+a\,d_0-d_1$. This is
zero by Lemma~\ref{lem:detrec}.
\item In the coordinate of $e_{r+s+k}$ with $2\le k<L$ it is
$-d_{k-2}+a\,d_{k-1}-d_k$. This is zero by Lemma~\ref{lem:detrec}.
\item In the last coordinate it is $-d_{L-2}+a\,d_{L-1}=d_L=d$.
\end{itemize}
So $xK$ is $d$ times the last standard basis row vector. The last row
of $\adj(K)$ has the same property, because $\adj(K)K=d\,I_m$. The
polynomial $d$ is monic of degree $m$, so it is not zero, and $K$ is
invertible over the field of rational functions in $a$. Hence the two
row vectors are equal.
\end{proof}

The sum \eqref{eq:wmsum} has $L$ terms. The next lemma gives a formula
for $w_m$ with only two of the determinants $d_k$. Put
\begin{equation}\label{eq:Theta}
\Theta=\Delta+\Lambda-\Phi_r-\Phi_s .
\end{equation}

\begin{lemma}\label{lem:wm}
We have $(a-2)\,w_m=d_L-d_{L-1}+\Theta$.
\end{lemma}
\begin{proof}
Since $d_{k+1}+d_{k-1}=a\,d_k$ for $0\le k<L$, we have
\[
(a-2)\,d_k=(d_{k+1}-d_k)-(d_k-d_{k-1})\qquad(0\le k<L).
\]
Summing over $k$, and using $d_0=\Delta$ and $d_{-1}=\Lambda$, we get
\begin{equation}\label{eq:sumd}
(a-2)\sum_{k=0}^{L-1}d_k=d_L-d_{L-1}-\Delta+\Lambda .
\end{equation}
Next, every row sum of $B$ is $a-2$, except the first and the last,
which are $a-1$. That is,
$B\ones=(a-2)\ones+\varepsilon_1+\varepsilon_{r+s}$. Multiply this
identity on the left by $y^\top\adj(B)$. Since $\adj(B)B=\Delta I_{r+s}$
and $y^\top\ones=2$, we obtain
\[
2\Delta=(a-2)\,y^\top\adj(B)\ones
+y^\top\adj(B)(\varepsilon_1+\varepsilon_{r+s}).
\]
By \eqref{eq:adjT}, the last term is
$P_{s+1}+P_s+P_r+P_{r+1}=\Phi_r+\Phi_s$. Therefore
\begin{equation}\label{eq:sumb}
(a-2)\,y^\top\adj(B)\ones=2\Delta-\Phi_r-\Phi_s .
\end{equation}
Adding \eqref{eq:sumd} and \eqref{eq:sumb} and using \eqref{eq:wmsum},
we get
$(a-2)\,w_m=d_L-d_{L-1}+\Delta+\Lambda-\Phi_r-\Phi_s=d_L-d_{L-1}+\Theta$.

\end{proof}

\subsection{Step 3. An invariant of the recurrence}

\begin{lemma}\label{lem:invariant}
For $1\le k\le L$,
\[
d_k^2-a\,d_kd_{k-1}+d_{k-1}^2=\Delta^2-a\Delta \Lambda+\Lambda^2 .
\]
\end{lemma}
\begin{proof}
Put $Q(x,z)=x^2-a\,xz+z^2$. Expanding the left-hand side shows that
$Q(ax-z,x)=Q(x,z)$. Since $d_{k+1}=a\,d_k-d_{k-1}$ for $0\le k<L$, it
follows that $Q(d_{k+1},d_k)=Q(d_k,d_{k-1})$ for these $k$. Hence, for
$1\le k\le L$,
\[
Q(d_k,d_{k-1})=Q(d_0,d_{-1})=\Delta^2-a\Delta\Lambda+\Lambda^2 .\qedhere
\]

\end{proof}

This is an analogue of Cassini's identity for Fibonacci numbers.

\subsection{\texorpdfstring{Step 4. A multiple of $q_0$ that does not depend on $L$}{Step 4. A multiple of q0 that does not depend on L}}
The four pairs of short branches give the following polynomials, by
\eqref{eq:DeltaUpsilon} and \eqref{eq:Theta}.
\begin{equation}\label{eq:corevalues}
\begin{array}{c|l}
(1,2)&\Delta=a^3-2a,\quad \Lambda=2a^2+2a-1,\quad\Theta=a^3+a^2-2a-1\\[3pt]
(1,3)&\Delta=a^4-3a^2+1,\quad \Lambda=2a^3+2a^2-3a-2,\\
     &\Theta=a^4+a^3-2a^2-2a-1\\[3pt]
(2,3)&\Delta=a^5-4a^3+3a,\quad \Lambda=2a^4+2a^3-4a^2-2a+1,\\
     &\Theta=a^5+2a^4-3a^3-6a^2+2a+3\\[3pt]
(2,4)&\Delta=a^6-5a^4+6a^2-1,\quad \Lambda=2a^5+2a^4-6a^3-4a^2+3a,\\
     &\Theta=a^6+2a^5-4a^4-7a^3+4a^2+4a-1
\end{array}
\end{equation}

\begin{lemma}\label{lem:certificate}
Let $a=n-2$, and let $q_0$ be as in Lemma~\ref{lem:gcd}. Then $q_0$
divides $\Delta^2-a\Delta \Lambda+\Lambda^2-\Theta^2$. Explicitly,
$q_0$ divides
\begin{equation}\label{eq:gcdBound}
\begin{aligned}
&2a(a-2)(a+2)\,\Phi_1\Phi_2&&\text{for the short branches }(1,2),\\
&2(a-2)\,\Phi_1^2\,\Phi_2\,\Phi_3&&\text{for the short branches }(1,3),\\
&2(a-1)(a-2)(a+2)\,\Phi_1^2\,\Phi_2\,\Phi_3&&\text{for the short branches }(2,3),\\
&2a(a-2)(a+2)\,\Phi_1\Phi_2\,\Phi_3\,\Psi&&\text{for the short branches }(2,4).
\end{aligned}
\end{equation}
\end{lemma}
\begin{proof}
We work modulo $q_0$. By definition $w_m\equiv0$, and
$d_L=d\equiv0$ by Lemma~\ref{lem:gcd}. Lemma~\ref{lem:wm} then gives
$d_{L-1}\equiv\Theta$. Now take $k=L$ in Lemma~\ref{lem:invariant}.
Since $d_L\equiv0$, the left-hand side is congruent to $d_{L-1}^2$,
hence to $\Theta^2$. Therefore
$\Theta^2\equiv\Delta^2-a\Delta \Lambda+\Lambda^2$, which is the first claim. With
the values \eqref{eq:corevalues}, the polynomial
$\Theta^2-\Delta^2+a\Delta \Lambda-\Lambda^2$ is equal to the corresponding product
in \eqref{eq:gcdBound}. This is checked by expanding both sides.
\end{proof}

The products in \eqref{eq:gcdBound} have few factors. In
Section~\ref{sec:congruences} we treat these factors one at a time. For
most of them it is enough to compute $d$ modulo the factor and to see
that the result is coprime to it. For the factors $a$ and $a-2$ this is
not always sufficient, and we use $w_m$ as well.

\subsection{\texorpdfstring{Two special values of $w_m$}{Two special values of wm}}
The values of $w_m$ needed for the factors $a$ and $a-2$ are the
following.

\begin{lemma}\label{lem:values}
\begin{enumerate}
\item[\textup{(a)}] At $a=0$ we have $w_m=1$ for the short branches $(1,2)$
when $L\equiv2\pmod4$, and $w_m=-1$ for the short branches $(2,3)$ when
$L\equiv0\pmod4$.
\item[\textup{(b)}] At $a=2$ we have $2w_m=-7L^2+15L+28$ for the
short branches $(1,2)$, $2w_m=-11L^2+21L+50$ for the short
branches $(1,3)$, and $2w_m=-23L^2+35L+102$ for the short
branches $(2,3)$.
\end{enumerate}
\end{lemma}
\begin{proof}
(a) At $a=0$ the sequence $(P_k)_{k\ge0}$ is $0,1,0,-1$, repeated. For
the short branches $(1,2)$, the values \eqref{eq:corevalues} are
$\Delta=0$, $\Lambda=-1$ and $\Theta=-1$. Hence $d_k=P_k$ by
\eqref{eq:dclosed}, and Lemma~\ref{lem:wm} gives
$-2w_m=P_L-P_{L-1}-1$. For $L\equiv2\pmod4$ this is $0-1-1=-2$. For
the short branches $(2,3)$ we have $\Delta=0$, $\Lambda=1$ and $\Theta=3$.
Hence $d_k=-P_k$ and $-2w_m=-P_L+P_{L-1}+3$. For $L\equiv0\pmod4$ this
is $0-1+3=2$.

(b) At $a=2$ we have $P_k=k$. For the short branches $(1,2)$,
\eqref{eq:dclosed} gives $d_k=4(k+1)-11k=4-7k$, and \eqref{eq:adjT}
gives $y^\top\adj(B)\ones=14$. By \eqref{eq:wmsum},
\[
2w_m=28+\sum_{k=0}^{L-1}(8-14k)=28+8L-7L(L-1)=-7L^2+15L+28 .
\]
For the short branches $(2,3)$ we get $d_k=6(k+1)-29k=6-23k$ and
$y^\top\adj(B)\ones=51$. Hence
$2w_m=102+12L-23L(L-1)=-23L^2+35L+102$.
For the short branches $(1,3)$ we get $d_k=5(k+1)-16k=5-11k$ and
$y^\top\adj(B)\ones=25$. Hence
$2w_m=50+10L-11L(L-1)=-11L^2+21L+50$.
\end{proof}

\section{The choice of the tree}\label{sec:congruences}
We first record some properties of the polynomials $P_k$ and $\Phi_k$.
Congruences between polynomials are understood in the ring of
polynomials in $a$ with integer coefficients.

\begin{lemma}[Periodicity]\label{lem:residues}
\begin{enumerate}
\item[\textup{(a)}] At $a=2$ we have $P_k=k$, and at $a=-2$ we have
$P_k=(-1)^{k-1}k$. At $a=0$ the sequence $(P_k)_{k\ge0}$ is $0,1,0,-1$,
repeated. At $a=1$ it is $0,1,1,0,-1,-1$, repeated.
\item[\textup{(b)}] Let $k\ge1$. Then
$P_{k+1+i}\equiv-P_{k-i}\pmod{\Phi_k}$ for $0\le i\le k$. The sequence
$(P_j)_{j\ge0}$ is periodic modulo $\Phi_k$ with period $2k+1$, and
$\Phi_{k+i}\equiv-\Phi_{k-i}\pmod{\Phi_k}$ for $0\le i\le k$.
\item[\textup{(c)}] Modulo $a-1$ and modulo $a+1$ we have
$P_L\equiv\pm1$ unless $3$ divides $L$. Modulo $a+1$ we have
$\Phi_L\equiv\pm1$ unless $L\equiv1\pmod3$. Modulo $\Phi_2$ we have
$\Phi_L\equiv\pm1$ or $\pm(a+1)$ unless $L\equiv2\pmod5$, and
$P_L\equiv\pm1$ or $\pm a$ unless $5$ divides $L$. Modulo
$\Phi_3$ we have $\Phi_L\equiv\pm1$, $\pm(a+1)$ or $\pm\Phi_2$ unless
$L\equiv3\pmod7$, and $P_L\equiv\pm1$, $\pm a$ or $\pm(a^2-1)$ unless
$7$ divides $L$. Modulo $\Psi$ we have $\Phi_L\equiv\pm1$, $\pm\Phi_2$ or
$\pm\Phi_3$ unless $L\equiv1\pmod3$.
\end{enumerate}
\end{lemma}
\begin{proof}
Part (a) follows from \eqref{eq:cont}. For (b), put $P_{-1}=-1$, so
that the recurrence in \eqref{eq:cont} also holds for $k=0$. The
polynomials $P_{k+1+i}+P_{k-i}$ with $-1\le i\le k+1$ then satisfy the
same recurrence in the index $i$. For $i=-1$ and $i=0$ they are both
equal to $\Phi_k$. Hence $\Phi_k$ divides all of them. For $i=k$ and
$i=k+1$ this gives $P_{2k+1}\equiv0$ and $P_{2k+2}\equiv1$, so the
sequence repeats after $2k+1$ steps. Adding two consecutive congruences
gives the statement on $\Phi_{k+i}$. Part (c) follows from (a) for the
modulus $a-1$. For the other moduli it follows from (b) with
$k=1,2,3,4$, because $\Phi_1=a+1$ and $\Psi$ divides $\Phi_4$.
\end{proof}

From now on $a=n-2$ again, and the symbols $P_k$, $\Phi_k$, $\Psi$,
$\Delta$, $\Lambda$ and $d_k$ denote the integers obtained at this
value. Every congruence between polynomials gives a congruence between
these integers. In particular, a polynomial $p$ with integer
coefficients satisfies $p(a)\equiv p(b)\pmod{a-b}$ for every integer
$b$.

\begin{lemma}[Coprimality]\label{lem:units}
The integers $a$, $a+1$ and $a+2$ are coprime to $\Phi_2$. The integers $a$,
$a-1$, $a+1$, $a+2$ and $\Phi_2$ are coprime to $\Phi_3$. The integers $a$,
$\Phi_2$ and $\Phi_3$ are coprime to $\Psi$.
\end{lemma}
\begin{proof}
This follows from the identities
\begin{gather*}
\Phi_2=a(a+1)-1{}=(a-1)(a+2)+1,\\
\Phi_3=a(a-1)(a+2)-1=(a+1)(a^2-2)+1,\\
\Phi_3=a\Phi_2-(a+1),\qquad
\Psi=a(a^2-3)+1=(a-1)^2(a+2)-1,\\
(a^2-2)\Phi_2-(a+1)\Psi=1,\qquad
\Phi_3-\Psi=(a-1)(a+2).
\end{gather*}
For instance, a common divisor of $\Phi_2$ and $\Phi_3$ divides $a+1$,
which is coprime to $\Phi_2$. A common divisor of $\Phi_3$ and $\Psi$
divides $(a-1)(a+2)$, which is coprime to $\Psi$.
\end{proof}

\begin{table}[ht]
\centering
\footnotesize\setlength{\tabcolsep}{3pt}
\begin{tabular}{c|cc|cc|cc|cc}
\hline
&\multicolumn{2}{c|}{branches $(1,2)$}&\multicolumn{2}{c|}{branches $(1,3)$}&\multicolumn{2}{c|}{branches $(2,3)$}&\multicolumn{2}{c}{branches $(2,4)$}\\
modulus&$(\Delta,\Lambda)$&$d$&$(\Delta,\Lambda)$&$d$&$(\Delta,\Lambda)$&$d$&$(\Delta,\Lambda)$&$d$\\
\hline
$a$&$(0,-1)$&$P_L$&$(1,-2)$&$P_{L+1}+2P_L$&$(0,1)$&$-P_L$&$(-1,0)$&$-P_{L+1}$\\
$a-1$&&&&&$(0,-1)$&$P_L$&&\\
$a+1$&$(1,-1)$&$\Phi_L$&$(-1,1)$&$-\Phi_L$&$(0,-1)$&$P_L$&$(1,-1)$&$\Phi_L$\\
$\Phi_2$&$(-1,1)$&$-\Phi_L$&$(0,-(a+2))$&$(a+2)\,P_L$&$(1,-1)$&$\Phi_L$&$(a,-a)$&$a\,\Phi_L$\\
$\Phi_3$&&&$(-a,a)$&$-a\,\Phi_L$&$(-1,1)$&$-\Phi_L$&$(0,-(a+2))$&$(a+2)\,P_L$\\
$\Psi$&&&&&&&$(-a,a)$&$-a\,\Phi_L$\\
$a-2$&$(4,11)$&$4-7L$&$(5,16)$&$5-11L$&$(6,29)$&$6-23L$&$(7,38)$&$7-31L$\\
$a+2$&$(-4,3)$&$\pm(L+4)$&$(5,-4)$&$\pm(L+5)$&$(-6,5)$&$\pm(L+6)$&$(7,-6)$&$\pm(L+7)$\\
\hline
\end{tabular}
\caption{Residues of $\Delta$, $\Lambda$ and $d=d_L$ for the four
pairs of short branches.}
\label{tab:residues}
\end{table}

\begin{lemma}[Residues of the determinant]\label{lem:dmod}
The integers $\Delta$, $\Lambda$ and $d$ satisfy the congruences of
Table~\ref{tab:residues}.
\end{lemma}
\begin{proof}
The residues of $\Delta$ and $\Lambda$ follow from
\eqref{eq:DeltaUpsilon} and Lemma~\ref{lem:residues}. Five entries
need a word. For the short branches $(1,3)$ and the modulus $\Phi_2$, the
congruences $P_4\equiv-1$ and $P_3\equiv-a$ give
$\Lambda\equiv-(a+1)^2$, and $(a+1)^2=\Phi_2+a+2$. For the short
branches $(1,3)$ and the modulus $\Phi_3$, the congruence
$P_4\equiv-P_3$ gives $\Lambda\equiv(a+1)P_3=\Phi_3+a$. For the short branches $(2,3)$ and the modulus $\Phi_3$, the
congruence $P_4\equiv-P_3$ gives
$\Lambda\equiv P_3\Phi_2=a\Phi_3+1$. For the short branches $(2,4)$ and the
modulus $\Phi_3$, the congruences $P_5\equiv-a$ and $P_4\equiv-P_3$ give
$\Lambda\equiv-(a+P_3)^2=-\Phi_2^2$, and $\Phi_2^2=(a+1)\Phi_3+a+2$. For the short branches $(2,4)$ and the
modulus $\Psi$, the congruence $P_5\equiv-P_4$ modulo $\Phi_4$ gives
$\Lambda\equiv P_4\Phi_2$, and then $P_4=\Psi+a-1$ and
$(a-1)\Phi_2=\Psi+a$ give $\Lambda\equiv a$. The residues of $d$ follow
from $d=\Delta P_{L+1}-\Lambda P_L$, from the definition
$\Phi_L=P_{L+1}+P_L$ and, for the moduli $a$, $a-2$ and $a+2$, from
Lemma~\ref{lem:residues}(a).
\end{proof}

\begin{proposition}\label{prop:rows}
Suppose that a case of Table~\ref{tab:rows} applies to $n$, and let
$q_0$ be the greatest common divisor of the integers $w_e$ for the
corresponding tree. Then $q_0=1$.
\end{proposition}
\begin{proof}
We use repeatedly that $q_0$ divides $d$ and $w_m$.

\emph{Step 1. The large factors.} We first translate the conditions of
Table~\ref{tab:rows}. Since $2n=L+c+r+s$, the integer
$n$ is congruent to $2(L+c+r+s)$ modulo $3$, to
$3(L+c+r+s)$ modulo $5$ and to
$4(L+c+r+s)$ modulo $7$. An inspection of the six cases
shows that $n$ has an excluded residue exactly when one of the following
congruences holds.
\begin{equation}\label{eq:Lconditions}
\begin{aligned}
&L\equiv1\pmod3\ \text{ or }\ L\equiv2\pmod5&&\text{for the short branches }(1,2)\\
&L\equiv1\pmod3\ \text{ or }\ 5\mid L\ \text{ or }\ L\equiv3\pmod7&&\text{for the short branches }(1,3)\\
&3\mid L\ \text{ or }\ L\equiv2\pmod5\ \text{ or }\ L\equiv3\pmod7&&\text{for the short branches }(2,3)\\
&L\equiv1\pmod3\ \text{ or }\ L\equiv2\pmod5\ \text{ or }\ 7\mid L&&\text{for the short branches }(2,4)
\end{aligned}
\end{equation}
For instance, in the case $(1,2;2)$ we have $L=2n-5$. Then
$L\equiv1\pmod3$ means $2n\equiv0\pmod3$, that is, $n\equiv0\pmod3$, and
$L\equiv2\pmod5$ means $2n\equiv2\pmod5$, that is, $n\equiv1\pmod5$.
Since the chosen case applies to $n$, the integer $L$ satisfies none of
the congruences listed in \eqref{eq:Lconditions} for its pair of short
branches. We now combine Table~\ref{tab:residues},
Lemma~\ref{lem:residues}(c) and Lemma~\ref{lem:units}. For the short branches
$(1,2)$, the integer $d$ is coprime to $a+1$ and $\Phi_2$. For the short
branches $(1,3)$, it is coprime to $a+1$, $\Phi_2$ and $\Phi_3$. For the short branches
$(2,3)$, it is coprime to $a-1$, $a+1$, $\Phi_2$ and $\Phi_3$. For the
branches $(2,4)$, it is coprime to $a+1$, $\Phi_2$, $\Phi_3$ and $\Psi$.
Moreover, $d\equiv\pm1\pmod{a+1}$ in all cases. By
Lemma~\ref{lem:certificate}, $q_0$ divides $2a(a-2)(a+2)$. For the short branches
$(2,3)$ it even divides $2(a-2)(a+2)$. For the short branches
$(1,3)$, it divides $2(a-2)$.

\emph{Step 2. The factor $a$.} For the case $(1,2;2)$ the integer $L$
is odd, so $d\equiv P_L\equiv\pm1\pmod a$. For the case $(2,4;2)$ the
integer $L$ is even, so $d\equiv-P_{L+1}\equiv\pm1\pmod a$. For the
case $(1,2;3)$ we have $L=2a-2$ with $a$ even, so that
$L\equiv2\pmod4$, and
Lemma~\ref{lem:values}(a) gives $w_m\equiv1\pmod a$. Hence $q_0$
divides $2(a-2)(a+2)$ in all six cases.

\emph{Step 3. The factor $2$.} If $a$ is odd, then $a+1$ is even and
$d\equiv\pm1\pmod{a+1}$, so $d$ is odd. Let $a$ be even. If $c=2$,
then $d\equiv\pm1\pmod a$ by Table~\ref{tab:residues}, because $L$ is
odd for the short branches $(1,2)$ and $(2,3)$ and even for the short branches $(1,3)$ and $(2,4)$. So
$d$ is odd. For the case $(1,2;3)$, Step~2 shows that $w_m$ is odd.
For the case $(2,3;3)$ we have $L=2a-4\equiv0\pmod4$, and
Lemma~\ref{lem:values}(a) gives $w_m\equiv-1\pmod a$, so $w_m$
is odd. Hence $q_0$ is odd in all
six cases, and $q_0$ divides $(a-2)(a+2)$.

\emph{Step 4. The factor $a+2=n$.} We have
$L=2a+4-c-r-s\equiv-c-r-s\pmod{a+2}$.
By Table~\ref{tab:residues}, $d\equiv\pm(c-1)\pmod n$ for the short branches
$(1,2)$ and $(2,3)$, and $d\equiv\pm1\pmod n$ for the cases $(1,3;2)$ and $(2,4;2)$.
Since $q_0$ is odd and $c$ is $2$ or $3$, it is coprime to $n$.

\emph{Step 5. The factor $a-2=n-4$.} We have
$L\equiv8-c-r-s\pmod{n-4}$. Table~\ref{tab:residues}
then gives the residue of $d$ modulo $n-4$ in each row.
\[
\begin{array}{c|cccccc}
\text{case}&(1,2;2)&(1,2;3)&(1,3;2)&(2,3;2)&(2,3;3)&(2,4;2)\\\hline
d&-17&-10&-17&-17&6&7
\end{array}
\]
Let $t$ be a common divisor of $q_0$ and $n-4$. Then $t$ is odd and
divides this residue.
\begin{itemize}
\item In the case $(2,3;3)$, $t$ divides $3$. Since
$n\not\equiv1\pmod3$, the integer $n-4$ is not divisible by $3$.

\item In the case $(1,2;3)$, $t$ divides $5$. Since $n\not\equiv4\pmod5$, the
integer $n-4$ is not divisible by $5$.

\item In the case $(2,4;2)$, $t$ divides $7$. Since $n\not\equiv4\pmod7$, the
integer $n-4$ is not divisible by $7$.

\item In the cases $(1,2;2)$, $(1,3;2)$ and $(2,3;2)$, $t$ divides $17$. Here
$L\equiv3$, $L\equiv2$ and $L\equiv1\pmod{n-4}$, respectively.
Lemma~\ref{lem:values}(b) then gives $2w_m\equiv10$, $2w_m\equiv48$
and $2w_m\equiv114\pmod{n-4}$. None of $10$, $48$ and $114$ is
divisible by $17$.
\end{itemize}
Hence $t=1$ in all six cases.
Steps 3 to 5 show that $q_0=1$.
\end{proof}

\begin{lemma}\label{lem:cover}
For every integer $n$, at least one case of Table~\ref{tab:rows} applies
to $n$.
\end{lemma}
\begin{proof}
Suppose first that $3$ does not divide $n$. If $n\not\equiv1\pmod5$,
the case $(1,2;2)$ applies. Otherwise, the case $(2,4;2)$ applies unless
$n\equiv4\pmod7$. In that last case the case $(2,3;2)$ applies if
$n\equiv1\pmod3$, and the case $(2,3;3)$ applies if $n\equiv2\pmod3$.

Suppose now that $3$ divides $n$. The case $(2,3;2)$ applies unless
$n\equiv2\pmod5$ or $n\equiv5\pmod7$. The case $(2,3;3)$ applies unless
$n\equiv0\pmod5$ or $n\equiv2\pmod7$. Suppose that neither applies. Since $n$ cannot be congruent to both
$2$ and $0$ modulo $5$, nor to both $5$ and $2$ modulo $7$, there are
two possibilities. Either $n\equiv2\pmod5$ and $n\equiv2\pmod7$, or
$n\equiv0\pmod5$ and $n\equiv5\pmod7$. In both of them the case $(1,3;2)$
applies.
\end{proof}

\section{Complementary determinants and a universal upper bound}\label{sec:upper}
For doubly stochastic matrices, indecomposability is equivalent to
connectedness of the bipartite support graph. An indecomposable doubly
stochastic matrix has fully indecomposable support. We write
$\tau(\Gamma)$ for the spanning-tree count of a connected graph $\Gamma$.

The next lemma is contained in the proof of the upper bound $D_n\le
n^{2n}$ in \cite{SinghMorneau}. We include the short argument for
completeness.

\begin{lemma}[Spanning-tree multiple of the denominator]\label{lem:tree-divisor}
Let $E$ be an indecomposable Erd\H{o}s matrix with bipartite support
graph $\Gamma$. Then $\lcd(E)$ divides $\tau(\Gamma)$.
\end{lemma}
\begin{proof}
The RCDS representation \cite[Theorem~2.1]{BrualdiDahl} supplies vectors $u,v$ such that
$E_{ij}=u_i+v_j$ on the support. The row- and column-sum constraints
are
\[
\begin{pmatrix}D_R&\mathsf S\\\mathsf S^\top&D_C\end{pmatrix}
\binom{u}{v}=\binom{\ones}{\ones},
\]
where $\mathsf S$ is the support matrix and $D_R,D_C$ are its row- and
column-degree diagonal matrices. Replacing $v$ by $-v$ and
multiplying the column equations by $-1$ gives the system of the graph
Laplacian of $\Gamma$ with right-hand side $(\ones,-\ones)^\top$, whose coordinates
sum to zero. Fix one potential to zero and delete the corresponding
redundant equation. The resulting reduced Laplacian has determinant
$\tau(\Gamma)$ by the Matrix--Tree Theorem. Cramer's rule
therefore shows that the potentials, and hence all supported entries
$u_i+v_j$, have denominators dividing $\tau(\Gamma)$.
The zero entries need no denominator.
\end{proof}

\begin{lemma}[Missing-edge determinant]\label{lem:missing}
Let $E$ be an indecomposable $n\times n$ Erd\H{o}s matrix,
$n\ge3$, with bipartite support graph $\Gamma$ and zero set $F=\{(k_f,\ell_f):1\le f\le m\}$, where $m\ge1$.
Define the symmetric integer matrices
\[
 \mathsf R_{ff'}=\delta_{k_f,k_{f'}},\quad \mathsf C_{ff'}=\delta_{\ell_f,\ell_{f'}},\quad
 K_F=nI_m-\mathsf R-\mathsf C,\quad
 T=nK_F+\ones\ones^{\top},
\]
where $\delta$ is the Kronecker delta, and put $h_F=n\det K_F+\ones^{\top}\adj(K_F)\ones$.
Then $T$ is positive definite, $\det T=n^{m-1}h_F$, $h_F>0$, $\lcd(E)\mid h_F$, and
\begin{equation}\label{eq:tauh}
 n^{m}\,\tau(\Gamma)=n^{2n-3}\,h_F .
\end{equation}
Equivalently $\tau(\Gamma)=n^{2n-3-m}h_F$. When $m>2n-3$ the exponent
is negative, and the identity states that $n^{m-2n+3}$ divides $h_F$.
\end{lemma}
\begin{proof}
\emph{Linear independence.} Let $\mathcal V$ be the space of $n\times n$ matrices with zero
row and column sums. Write $\varepsilon_1,\dots,\varepsilon_n$ for
the standard basis of $\mathbb R^n$. The orthogonal projection of the matrix unit
$\varepsilon_k\varepsilon_\ell^\top$ onto $\mathcal V$ is
\[
 Q_{k\ell}=(\varepsilon_k-n^{-1}\ones)(\varepsilon_\ell-n^{-1}\ones)^\top.
\]
The vectors $Q_f=Q_{k_f\ell_f}$ are linearly independent.
Indeed, a linear combination $M=\sum_f\varphi_f\,\varepsilon_{k_f}\varepsilon_{\ell_f}^\top$ with
$\sum_f\varphi_fQ_f=0$ is in $\mathcal V^\perp$; hence
$M_{ij}=\beta_i+\gamma_j$. Since $M$ vanishes on all support edges, $\beta_i=-\gamma_j$
whenever $(i,j)$ belongs to the support. Connectivity propagates
this equality along paths: all $\beta_i$ are equal and all
$\gamma_j$ are their negatives. Thus $\beta_i+\gamma_j=0$
for all $(i,j)$, and $M=0$.

\emph{Representation of $E$.} By the Brualdi--Dahl representation, $E_{ij}=u_i+v_j$ at every
supported position. If $Z\in\mathcal V$ and $Z_{k_f\ell_f}=0$ for each
$f$, then
$\langle E,Z\rangle=\sum_{i,j}(u_i+v_j)Z_{ij}=0$.
For $Z\in\mathcal V$, we have $\langle Q_f,Z\rangle=Z_{k_f\ell_f}$;
thus the constrained subspace is
$\mathcal V\cap\operatorname{span}\{Q_f\}^{\perp}$, whose orthogonal
complement within $\mathcal V$ is $\operatorname{span}\{Q_f\}$.
Since $E-\ones\ones^\top/n\in\mathcal V$, its orthogonality to
this constrained subspace forces
$E-\ones\ones^\top/n$ to belong to the span of the $Q_f$. Therefore
\[
 E=\frac1n\ones\ones^\top-\sum_f\mu_f Q_f.
\]

\emph{The determinant of $T$.} Since $\langle Q_f,Q_{f'}\rangle=T_{ff'}/n^2$, imposing the $m$
zero constraints gives $T\mu=n\ones$, where
\[
 T_{ff'}=(n\,\delta_{k_f,k_{f'}}-1)(n\,\delta_{\ell_f,\ell_{f'}}-1)
       =n(K_F)_{ff'}+1.
\]
Here $T$ is $n^2$ times the Gram matrix of the independent
vectors $Q_f$, so $T$ is positive definite. Recall the rank-one determinant identity
$\det(A+uv^\top)=\det A+v^\top\adj(A)u$, which is valid even when $A$ is
singular. With $A=nK_F$, $u=v=\ones$ and
$\adj(nK_F)=n^{m-1}\adj(K_F)$, it gives
\[
 \det T=n^m\det K_F+n^{m-1}\ones^\top\adj(K_F)\ones
 =n^{m-1}h_F.
\]
In particular $h_F>0$.

\emph{Integrality.} The identity $T\adj(K_F)\ones=h_F\ones$ implies
$\mu=(n/h_F)\adj(K_F)\ones$. Consequently
\[
 E_{ij}=\frac{h_F-\sum_f
 (n\,\delta_{i,k_f}-1)(n\,\delta_{j,\ell_f}-1)\bigl(\adj(K_F)\ones\bigr)_f}{nh_F}.
\]
The numerator is divisible by $n$: each product in the sum is
$1$ modulo $n$, and $h_F\equiv\ones^\top\adj(K_F)\ones\pmod n$.
Thus $h_FE$ is integral and $\lcd(E)\mid h_F$.

\emph{The spanning-tree identity.} For completeness, we derive the spanning-tree identity explicitly;
related formulas for complements of bipartite graphs appear in
\cite{GongYanLi}. Let $\mathcal L_0^+$ be the Moore--Penrose pseudoinverse
of the Laplacian of $K_{n,n}$, and orient each missing edge from its
row vertex to its column vertex, with incidence vector $z_f$.
Let $\mathcal L_0$ and $\mathcal L_\Gamma$ be the Laplacians of $K_{n,n}$
and $\Gamma$, respectively, and let $Z$ be the matrix with columns $z_f$.
Then $\mathcal L_\Gamma=\mathcal L_0-ZZ^\top$. Restricting both Laplacians
to $\ones_{2n}^{\perp}$, on which $\mathcal L_0$ is invertible, the
Matrix--Tree Theorem and the matrix determinant lemma give
\[
 \frac{\tau(\Gamma)}{\tau(K_{n,n})}
 =\det\bigl(I_m-(z_f^\top \mathcal L_0^+z_{f'})_{f,f'}\bigr).
\]
To verify the needed pseudoinverse entries, decompose each
$z_f$ into the row-centered and column-centered subspaces, on which
the Laplacian of $K_{n,n}$ has eigenvalue $n$, and the span of
$(\ones,-\ones)$, on which it has eigenvalue $2n$.
More explicitly, put $x_f=\varepsilon_{k_f}-n^{-1}\ones$ and
$x'_f=\varepsilon_{\ell_f}-n^{-1}\ones$ in $\mathbb R^n$. Then
$z_f=(x_f,-x'_f)+n^{-1}(\ones,-\ones)$ is an orthogonal
decomposition into the stated eigenspaces, and
\[
\langle x_f,x_{f'}\rangle=\mathsf R_{ff'}-\frac1n,\qquad
\langle x'_f,x'_{f'}\rangle=\mathsf C_{ff'}-\frac1n.
\]
The last summand contributes $n^{-2}$ to
$z_f^\top \mathcal L_0^+z_{f'}$, since
$\bigl\lVert(\ones,-\ones)\bigr\rVert^2=2n$ and its eigenvalue is
$2n$. The resulting inner products give
$z_f^\top \mathcal L_0^+z_{f'}=(\mathsf R_{ff'}+\mathsf C_{ff'})/n-1/n^2$,
so the matrix on the right is $T/n^2$.
Since $\tau(K_{n,n})=n^{2n-2}$, equation \eqref{eq:tauh}
follows.
\end{proof}

The formula obtained in the proof of Lemma~\ref{lem:missing} can be
read in the converse direction. Combined with the nonnegativity criterion
of \cite{Morneau}, it characterizes the zero sets of indecomposable
Erd\H{o}s matrices.

\begin{proposition}[Zero-set criterion]\label{prop:zeroset}
Let $n\ge3$ and let $F=\{(k_f,\ell_f):1\le f\le m\}$, $m\ge1$, be a set of
positions whose complement is the edge set of a connected spanning
subgraph of $K_{n,n}$. Define $K_F$ and $h_F$ as in
Lemma~\ref{lem:missing}, and put
\[
d_F=\det K_F,\qquad w=\adj(K_F)\ones,\qquad
R_i=\sum_{f:\,k_f=i}w_f,\qquad C_j=\sum_{f:\,\ell_f=j}w_f .
\]
Then $h_F>0$, and $F$ is the zero set of an Erd\H{o}s matrix if and only if
\[
d_F+R_i+C_j>0\quad\bigl((i,j)\notin F\bigr)
\qquad\text{and}\qquad
w_f\ge0\quad(1\le f\le m).
\]
In that case the matrix is unique and is given by
$E_{ij}=(d_F+R_i+C_j)/h_F$ for $(i,j)\notin F$.
\end{proposition}
\begin{proof}
The linear independence of the vectors $Q_f$ in the proof of
Lemma~\ref{lem:missing} uses only the connectedness of the complement of
$F$. Hence $T$ is positive definite, $h_F>0$, and
$\mu=(n/h_F)w$ is the unique solution of $T\mu=n\ones$. Put
$\widetilde E=\ones\ones^\top/n-\sum_f\mu_fQ_f$. The computation in that proof,
together with $h_F=nd_F+\sum_fw_f$, gives the following formula, in
which we put $w_{(i,j)}=0$ for $(i,j)\notin F$.
\[
\widetilde E_{ij}=\frac{d_F+R_i+C_j-n\,w_{(i,j)}}{h_F}.
\]
The matrix $\widetilde E$ has unit row and column sums, and it vanishes on $F$
because $K_Fw=d_F\ones$ reads $nw_f-R_{k_f}-C_{\ell_f}=d_F$. With
$u_i=(d_F+R_i)/h_F$ and $v_j=C_j/h_F$ we have $\widetilde E_{ij}=u_i+v_j$ off $F$,
whereas $u_{k_f}+v_{\ell_f}=nw_f/h_F$ at each position of $F$.

If the two conditions hold, $\widetilde E$ is doubly stochastic with zero set
exactly $F$ and a connected support graph, hence fully indecomposable.
Moreover, every supported permutation diagonal has sum
$\sum_i u_i+\sum_j v_j$, so $\widetilde E$ is an RCDS matrix.
All its cross-sums $u_i+v_j$ are nonnegative. By
\cite[Theorem~3.1]{Morneau} it is an Erd\H{o}s matrix. Conversely, an
Erd\H{o}s matrix $E$ with zero set $F$ is indecomposable, and the proof of
Lemma~\ref{lem:missing} shows $E=\widetilde E$. Its supported entries are positive,
and \cite[Theorem~3.1]{Morneau} forces $nw_f/h_F=u_{k_f}+v_{\ell_f}\ge0$.
\end{proof}

Lemma~\ref{lem:erdos} is a special case of
Proposition~\ref{prop:zeroset}. For the sets $F$ of
Section~\ref{sec:trees}, the positivity of $w$ follows from the
positivity of the entries of $K^{-1}$.

\begin{proposition}[Universal upper estimate]\label{prop:upper}
For $n\ge3$,
\begin{equation}\label{eq:upper}
 D_n\le n^{2n-2}\left(1-\frac1n\right)^{4n-6}
 \le e^{-4+5/n}\,n^{2n-2}.
\end{equation}
\end{proposition}
\begin{proof}
We first justify the exponential form. Since
$\log(1-x)\le-x-x^2/2$ for $0<x<1$,
\[
(4n-6)\log\Bigl(1-\frac1n\Bigr)\le-(4n-6)\Bigl(\frac1n+\frac1{2n^2}\Bigr)
=-4+\frac4n+\frac3{n^2}\le-4+\frac5n .
\]
It remains to prove the first inequality in \eqref{eq:upper}.

First let $E$ be an indecomposable Erd\H{o}s matrix of order $n$,
with support graph $\Gamma$ and with $m$ zero entries.
Put $\rho=(1-1/n)^2$. Suppose first that $m\ge1$. The diagonal entries of the
positive-definite matrix $T$ in Lemma~\ref{lem:missing} are
$(n-1)^2$. Hadamard's inequality and \eqref{eq:tauh} yield
\[
 \tau(\Gamma)\le n^{2n-2}\rho^m.
\]
If $m=0$, the additive representation and row and column sums force
$E=\ones\ones^\top/n$, and hence
$\lcd(E)=n=n^{m+1}\rho^m$.
If $1\le m\le2n-3$, Lemma~\ref{lem:missing} gives
$\lcd(E)\le h_F\le n^{m+1}\rho^m$.
For $m\ge2n-3$, Lemma~\ref{lem:tree-divisor} gives
$\lcd(E)\le n^{2n-2}\rho^m$.
The first bound increases with $m$ because
$n\rho=(n-1)^2/n>1$ for $n\ge3$, while the second decreases
with $m$. Their common value at $m=2n-3$ is $n^{2n-2}\rho^{2n-3}$, the middle term of \eqref{eq:upper}.

For a decomposable Erd\H{o}s matrix, independent row and column
permutations give a direct sum of indecomposable doubly stochastic
blocks $E_1,\ldots,E_k$ of orders $n_1,\ldots,n_k$, where
$k\ge2$ and $\sum_i n_i=n$. Each block is itself Erd\H{o}s:
maximal diagonal sums and squared Frobenius norms are additive under
direct sums, while the Marcus--Ree inequality holds separately for
every block. Indeed, a permutation of the full matrix induces a
partial matching in each block, which can be extended to a permutation
of that block without decreasing its sum, by nonnegativity. Conversely,
combining maximizing block permutations gives a permutation of the
full matrix. This proves additivity of maximal diagonal sums.
Equality for the full matrix therefore forces equality
for each block. By Lemma~\ref{lem:tree-divisor} and monotonicity of spanning-tree
counts under edge addition,
\[
\lcd(E_i)\le\tau(\Gamma_i)\le\tau(K_{n_i,n_i})
=n_i^{2n_i-2}.
\]
Here the expression equals $1$ when $n_i=1$. Since the least
common denominator of a direct sum is the least common multiple
of the block denominators, each $n_i\le n-1$, and
$\sum_i(2n_i-2)=2n-2k\le2n-4$, we obtain
\[
 \lcd(E)\le \prod_i n_i^{2n_i-2}
 \le (n-1)^{2n-4}
 \le n^{2n-2}\rho^{2n-3}.
\]
Indeed, dividing the right-hand side by $(n-1)^{2n-4}$ gives
$n^2(1-1/n)^{2n-2}$. Since $\log(1-x)\ge-x/(1-x)$ for $0<x<1$, we have
$\log(1-1/n)\ge-1/(n-1)$, so this quotient is at least $n^2e^{-2}>1$ for
$n\ge3$.
\end{proof}

\section{Proof of the main theorem}\label{sec:main}
We now combine the two parts of the paper. Let $E$ be one of the
matrices of Section~\ref{sec:trees}, with common denominator $h$, and
let $g=h/\lcd(E)$ be the factor that cancels.
Sections~\ref{sec:trees}--\ref{sec:congruences} bound $g$ from above.
Section~\ref{sec:upper} bounds it from below, because $\lcd(E)$ divides
the number of spanning trees of the support graph. The two bounds
coincide, and this determines $\lcd(E)$.

\begin{proposition}\label{prop:lcdtau}
Suppose that a case of Table~\ref{tab:rows} applies to $n$. Let $E$ be
the matrix of Lemma~\ref{lem:erdos} for the corresponding tree, and let
$\Gamma$ be its support graph. Then
\begin{equation}\label{eq:lcdtau}
\lcd(E)=\tau(\Gamma)=n^{c-3}\,h .
\end{equation}
\end{proposition}
\begin{proof}
The matrix $E$ is an indecomposable Erd\H{o}s matrix with zero set $F$,
and $F$ has $m=2n-c$ elements. The matrix $K_F$ of
Lemma~\ref{lem:missing} is the matrix $K$ of Section~\ref{sec:trees},
so that $h_F=h$. Lemma~\ref{lem:missing} therefore gives
$\tau(\Gamma)=n^{2n-3-m}h=n^{c-3}h$.

\emph{Lower bound for $g$.} By Lemma~\ref{lem:tree-divisor},
$\lcd(E)$ divides $\tau(\Gamma)$. The quotient is
$n^{c-3}h/\lcd(E)=g/n^{3-c}$. Hence $n^{3-c}$ divides $g$.

\emph{Upper bound for $g$.} By Lemma~\ref{lem:gcd}, $g$ divides $nq_0$.
By Proposition~\ref{prop:rows}, $q_0=1$. If $c=2$, it follows that $g$
divides $n$. If $c=3$, then $g=q_0=1$ by Lemma~\ref{lem:gcd}. In both
cases $g$ divides $n^{3-c}$.

Hence $g=n^{3-c}$, and $\lcd(E)=h/g=n^{c-3}h=\tau(\Gamma)$.
\end{proof}

The last ingredient is a lower bound for the determinant $d$. It uses
only the properties of the graph $H$ recorded in Section~\ref{sec:trees}.

\begin{lemma}[Determinant growth]\label{lem:spectral}
Let $d=\det K$ be as in Section~\ref{sec:trees}, for one of the six
families of trees of Table~\ref{tab:rows}. Then
\begin{equation}\label{eq:explicitdet}
 d\ge e^{-4-10/n}\, n^{m}.
\end{equation}
\end{lemma}
\begin{proof}
The graph $H$ has $m$ vertices, $m$ edges and maximum degree three.
The eigenvalues $\lambda_j$ of $A_H$ therefore satisfy
\[
 |\lambda_j|\le3,\qquad
 \sum_j\lambda_j=0,\qquad
 \sum_j\lambda_j^2=2m.
\]
For real $x$ with $|x|\le3/a$ we have
$\log(1-x)\ge-x-x^2/\bigl(2(1-3/a)\bigr)$.
Indeed, the power series for $-\log(1-x)$ gives
$\sum_{k\ge2}x^k/k\le\sum_{k\ge2}|x|^k/k
\le x^2/\bigl(2(1-|x|)\bigr)
\le x^2/\bigl(2(1-3/a)\bigr)$, since $3/a<1$.
Taking $x=\lambda_j/a$ and summing over the eigenvalues, we get
\begin{equation}\label{eq:logd}
 \log(d)=m\log(a)+\sum_j\log\bigl(1-\lambda_j/a\bigr)
 \ge m\log(a)-\frac{m}{a(a-3)} .
\end{equation}
Since $a=n-2$ and $m\le2n-1$, this gives
\[
 \log(d)-m\log(n)\ \ge\ (2n-1)\log\Bigl(1-\frac2n\Bigr)-\frac{2n-1}{(n-2)(n-5)} .
\]
For $0\le x\le1/4$ we have $-\log(1-x)\le x+x^2/2+x^3/2$.
Indeed, the remaining terms of the power series satisfy
$\sum_{k\ge3}x^k/k\le x^3/\bigl(3(1-x)\bigr)\le x^3/2$.
With $x=2/n$ the first term on the right is therefore at least
\[
-(2n-1)\Bigl(\frac2n+\frac2{n^2}+\frac4{n^3}\Bigr)
\ge-4-\frac2n-\frac6{n^2}\ge-4-\frac{11}{4n}.
\]
Since $n-2\ge3n/4$ and $n-5\ge3n/8$, the second term is at least
$-64/(9n)$. As $11/4+64/9<10$, the lemma follows.
\end{proof}

\begin{proof}[Proof of Theorem~\ref{thm:main}]
Let $n\ge8$. By Lemma~\ref{lem:cover}, some case of
Table~\ref{tab:rows} applies to $n$. Let $E$ be the corresponding
matrix. It is an indecomposable Erd\H{o}s matrix by
Lemma~\ref{lem:erdos}, so $D_n^{\mathrm{ind}}\ge\lcd(E)$. Since the
coordinates of $w$ are positive, \eqref{eq:dw} gives $h\ge nd$.
Proposition~\ref{prop:lcdtau} and Lemma~\ref{lem:spectral} then give
\[
\lcd(E)=n^{c-3}\,h\ge n^{c-2}\,d
\ge e^{-4-10/n}\,n^{c-2}\,n^{m}=e^{-4-10/n}\,n^{2n-2},
\]
because $m=2n-c$. This is the lower bound in \eqref{eq:main}. The
inequality $D_n^{\mathrm{ind}}\le D_n$ is clear, and the two upper
bounds are Proposition~\ref{prop:upper}. Finally, both outer terms of
\eqref{eq:main} are asymptotic to $e^{-4}n^{2n-2}$. This proves
\eqref{eq:asymptotic}.
\end{proof}

\begin{proof}[Proof of Corollary~\ref{cor:ind}]
Let $n\ge8$, and let $E$ be a decomposable Erd\H{o}s matrix of order
$n$. We show that $\lcd(E)<D_n^{\mathrm{ind}}$. Since
$D_n^{\mathrm{ind}}\le D_n$, such a matrix cannot have denominator
$D_n$.

By the last part of the proof of Proposition~\ref{prop:upper},
$\lcd(E)\le(n-1)^{2n-4}$. Since $\log(1-1/n)\le-1/n$, we have
$(n-1)^{2n-4}\le e^{-2+4/n}\,n^{2n-4}$. By Theorem~\ref{thm:main},
$D_n^{\mathrm{ind}}\ge e^{-4-10/n}\,n^{2n-2}$. It therefore suffices to
check that $e^{-2+4/n}\,n^{2n-4}<e^{-4-10/n}\,n^{2n-2}$, that is,
$e^{2+14/n}<n^2$. For $n\ge8$ this holds, because
$e^{2+14/n}\le e^{15/4}<43<n^2$.
\end{proof}

\subsection{\texorpdfstring{The matrices attaining $D_n$}{The matrices attaining Dn}}
We first restate the lower bound for the constructed matrices in a form
that keeps one more factor.

\begin{lemma}\label{lem:qlower}
Let $E_0$ be the matrix of Lemma~\ref{lem:erdos} for a case of
Table~\ref{tab:rows} that applies to $n$. Let $k=2n-c$ be its number of zero
entries. Then
\[
\frac{\lcd(E_0)}{n^{2n-2}}>\Bigl(1-\frac2n\Bigr)^{k}\Bigl(1+\frac2n\Bigr)
\exp\Bigl(-\frac{k}{(n-2)(n-5)}\Bigr).
\]
\end{lemma}
\begin{proof}
Let $K$, $d$, $w$ and $h$ be attached to $E_0$ as in
Section~\ref{sec:trees}, with $a=n-2$. By Proposition~\ref{prop:lcdtau}
and \eqref{eq:dw},
\[
\lcd(E_0)=n^{c-3}h=n^{c-3}\,d\,\bigl(n+\ones^\top K^{-1}\ones\bigr).
\]
The series for $K^{-1}$ in Section~\ref{sec:trees} has nonnegative
terms, and its first term is $a^{-1}I_k$. Hence
$\ones^\top K^{-1}\ones\ge k/(n-2)>2$, because $k\ge2n-3$. With $k$ in the role of $m$, \eqref{eq:logd} gives
$d\ge(n-2)^k\exp\bigl(-k/((n-2)(n-5))\bigr)$. Since
$n^{c-3}\,n^{k+1}=n^{2n-2}$, the lemma follows.
\end{proof}

The second ingredient is a refinement of the bound
$\tau(\Gamma)\le n^{2n-2}\rho^m$ from the proof of
Proposition~\ref{prop:upper}. It takes into account the zero entries that
lie in a common row.

\begin{lemma}\label{lem:rowblocks}
Let $E$ be an indecomposable $n\times n$ Erd\H{o}s matrix, $n\ge3$, with
support graph $\Gamma$ and with $m\ge1$ zero entries.
Let $b_i$ be the
number of zero entries in row $i$. Then
\[
\tau(\Gamma)\le n^{2n-2}\Bigl(1-\frac1n\Bigr)^{m}\,
\prod_{i=1}^n\Bigl(1-\frac{b_i}n\Bigr).
\]
\end{lemma}
\begin{proof}
By Lemma~\ref{lem:missing}, $n^m\tau(\Gamma)=n^{2n-3}h_F$ and
$\det T=n^{m-1}h_F$. Hence
\begin{equation}\label{eq:tauT}
\tau(\Gamma)=n^{2n-2}\det(T/n^2).
\end{equation}
List the zero positions row by row. The diagonal entries of $T$ are
$(n-1)^2$. If two distinct zero positions lie in the same row, the
corresponding entry of $T$ is $(n-1)\cdot(-1)=-(n-1)$. Hence the
principal submatrix of $T/n^2$ attached to a row with $b_i\ge1$ zero
entries is $(1-1/n)\bigl(I_{b_i}-J_{b_i}/n\bigr)$, where $J_{b_i}$ is
the all-ones matrix. By the rank-one determinant identity,
$\det\bigl(I_{b_i}-J_{b_i}/n\bigr)=1-b_i/n$. The determinant of this
submatrix is therefore $(1-1/n)^{b_i}(1-b_i/n)$. A row without zero
entries contributes no submatrix, and the corresponding factor in the
statement is $1$. Since $T$ is positive definite, Fischer's inequality
bounds $\det(T/n^2)$ by the product of these determinants.
\end{proof}

\begin{proof}[Proof of Corollary~\ref{cor:tau}]
Let $n\ge22$, and let $E$ be an Erd\H{o}s matrix of order $n$ with
$\lcd(E)=D_n$. By Corollary~\ref{cor:ind}, $E$ is indecomposable. Let
$\Gamma$ be its support graph and $m$ its number of zero entries. Put
\[
\rho=\Bigl(1-\frac1n\Bigr)^2,\qquad M_n=n^{2n-2}\rho^{2n-3}.
\]
By Theorem~\ref{thm:main}, $M_n\le e^{-4+5/n}n^{2n-2}$ and
$D_n\ge e^{-4-10/n}n^{2n-2}$. Since $15/22<\log(2)$, this gives
\begin{equation}\label{eq:UD}
M_n\le e^{15/n}D_n<2D_n .
\end{equation}

\emph{The lower bound for $m$.} Suppose that $m\le2n-4$. The proof of
Proposition~\ref{prop:upper} gives $\lcd(E)\le n^{m+1}\rho^m$, and this
bound increases with $m$. Hence
$D_n\le n^{2n-3}\rho^{2n-4}=M_n/(n\rho)$. Since $n\rho=(n-1)^2/n\ge2$,
we get $D_n\le M_n/2$, which contradicts \eqref{eq:UD}. So $m\ge2n-3$.

\emph{The denominator.} Since $m\ge2n-3$, the proof of
Proposition~\ref{prop:upper} gives
$\tau(\Gamma)\le n^{2n-2}\rho^m\le M_n$. By
Lemma~\ref{lem:tree-divisor}, $\tau(\Gamma)/D_n$ is a positive integer.
By \eqref{eq:UD} it is less than $2$. Hence $\tau(\Gamma)=D_n$.

\emph{The comparison matrix.} Let $c$ be the largest value for which a
case of Table~\ref{tab:rows} applies to $n$, and let $E_0$ be the matrix
of Lemma~\ref{lem:erdos} for such a case. It has $k=2n-c$ zero entries,
with $c\in\{2,3\}$, and $q=\lcd(E_0)$ satisfies $q\le D_n$.

\emph{The upper bound for $m$.} Suppose that $m\ge k+1$. We show that
$\tau(\Gamma)<q$, which contradicts $\tau(\Gamma)=D_n\ge q$. This gives
$m\le k$. So $m\le2n-2$ in all cases, and $m\le2n-3$ when a case with
$c=3$ applies to $n$.

Put $\kappa=1-1/n$ and $\omega=1-2/n$, and let $b_i$ be the number of
zero entries of $E$ in row $i$. By Lemma~\ref{lem:rowblocks},
\[
\frac{\tau(\Gamma)}{n^{2n-2}}\le\kappa^{m}\prod_{i=1}^n\Bigl(1-\frac{b_i}n\Bigr).
\]
For every integer $0\le b\le n-1$ we have
\begin{equation}\label{eq:bernoulli}
1-\frac bn\le\kappa\Bigl(\frac\omega\kappa\Bigr)^{b-1}.
\end{equation}
Indeed, $\omega/\kappa=1-1/(n-1)$. For $b\ge1$, Bernoulli's inequality
gives $(\omega/\kappa)^{b-1}\ge1-(b-1)/(n-1)$, and multiplication by
$\kappa$ gives \eqref{eq:bernoulli}. For $b=0$, \eqref{eq:bernoulli}
reads $\omega\le\kappa^2$. Multiplying \eqref{eq:bernoulli} over the
rows, we get
$\prod_i(1-b_i/n)\le\kappa^{n}(\omega/\kappa)^{m-n}$. Since
$m-n\ge k+1-n=n-c+1$ and $\omega<1$, it follows that
\begin{equation}\label{eq:competitor}
\frac{\tau(\Gamma)}{n^{2n-2}}\le\kappa^{2n}\,\omega^{m-n}
\le\kappa^{2n}\,\omega^{n-c+1}.
\end{equation}
By Lemma~\ref{lem:qlower} and $k\le2n-1$,
\begin{equation}\label{eq:qlower}
\frac{q}{n^{2n-2}}
>\omega^{k}\,\Bigl(1+\frac2n\Bigr)\exp\Bigl(-\frac{2n-1}{(n-2)(n-5)}\Bigr).
\end{equation}
Divide the right-hand side of \eqref{eq:qlower} by that of
\eqref{eq:competitor}. Since $k-(n-c+1)=n-1$ and
$\omega/\kappa^2=1-1/(n-1)^2$, the logarithm of the quotient is
\[
n\log\Bigl(1-\frac1{(n-1)^2}\Bigr)+\log\Bigl(\frac{1+2/n}{1-2/n}\Bigr)
-\frac{2n-1}{(n-2)(n-5)} .
\]
We use $\log(1-x)\ge-x/(1-x)$ and $\log\bigl((1+x)/(1-x)\bigr)>2x$ for
$0<x<1$. The first term is at least $-1/(n-2)$, and the second is
greater than $4/n$. The logarithm is therefore greater than
\[
-\frac1{n-2}+\frac4n-\frac{2n-1}{(n-2)(n-5)}=\frac{n-20}{n(n-5)}>0 .
\]
Hence $\tau(\Gamma)<q$.
\end{proof}

\begin{remark}\label{rem:zeros}
The case $(1,2;3)$ applies to every $n$ divisible by $30$. For such $n$,
Corollary~\ref{cor:tau} shows that every matrix attaining $D_n$ has
exactly $2n-3$ zero entries. More generally, the same conclusion holds
for every $n\ge22$ to which a case with $c=3$ applies. The conditions of
Table~\ref{tab:rows} depend only on $n$ modulo $210$. The case $(1,2;3)$
applies to $56$ residue classes, the case $(2,3;3)$ to $96$, and both of
them to $18$. So a case with $c=3$ applies to $134$ of the $210$ residue
classes. 
\end{remark}

\subsection{The second term of the expansion}
\begin{proposition}\label{prop:second}
As $n\to\infty$,
\begin{equation}\label{eq:second}
e^{-4}\,n^{2n-2}\bigl(1-O(n^{-2})\bigr)\le D_n\le
e^{-4}\,n^{2n-2}\Bigl(1+\frac2n+O(n^{-2})\Bigr).
\end{equation}
Along the integers $n$ to which a case of Table~\ref{tab:rows} with
$c=3$ applies,
\[
D_n=e^{-4}\,n^{2n-2}\Bigl(1+\frac2n+O(n^{-2})\Bigr).
\]
Along the integers $n\ge22$ for which some matrix attaining $D_n$ has
$2n-2$ zero entries,
\[
D_n=e^{-4}\,n^{2n-2}\bigl(1+O(n^{-2})\bigr).
\]
In particular,
\[
\limsup_{n\to\infty}\,n\Bigl(\frac{e^{4}D_n}{n^{2n-2}}-1\Bigr)=2 .
\]
\end{proposition}
\begin{proof}
\emph{The upper bounds.} Let $n\ge22$, and let $E$ be an Erd\H{o}s matrix
with $\lcd(E)=D_n$, with support graph $\Gamma$ and with $m$ zero
entries. By Corollary~\ref{cor:ind}, $E$ is indecomposable. By
Corollary~\ref{cor:tau}, $D_n=\tau(\Gamma)$ and $m\ge2n-3$. Put
$\Sigma=I_m-T/n^2$, where $T$ is the matrix of Lemma~\ref{lem:missing}.
By \eqref{eq:tauT},
\[
\frac{D_n}{n^{2n-2}}=\det(I_m-\Sigma).
\]
The matrix $T/n^2$ is the Gram matrix of the matrices $Q_f$, which are
the orthogonal projections of matrix units. The matrix units
$\varepsilon_{k_f}\varepsilon_{\ell_f}^{\top}$ are orthonormal in the
Frobenius inner product, and orthogonal projection onto $\mathcal V$
does not increase the Frobenius norm. Hence
$x^\top(T/n^2)x\le\|x\|^2$ for every $x\in\mathbb R^m$. Since $T$ is
positive definite, the eigenvalues $\sigma_1,\dots,\sigma_m$ of $\Sigma$
lie in $[0,1)$. Using $\log(1-x)\le-x-x^2/2$ for $0\le x<1$, we get
\begin{equation}\label{eq:traces}
\log\Bigl(\frac{D_n}{n^{2n-2}}\Bigr)=\sum_{i}\log(1-\sigma_i)
\le-\operatorname{tr}(\Sigma)-\frac12\operatorname{tr}(\Sigma^2).
\end{equation}
The diagonal entries of $\Sigma$ are $\alpha=1-(n-1)^2/n^2=(2n-1)/n^2$.
If two distinct zero positions lie on a common line, the corresponding
entry of $T$ is $-(n-1)$, and that of $\Sigma$ is $\beta=(n-1)/n^2$. Let
$p$ be the number of unordered pairs of zero positions on a common
line. Then $\operatorname{tr}(\Sigma)=m\alpha$ and
$\operatorname{tr}(\Sigma^2)\ge m\alpha^2+2p\beta^2$. A row with $b$ zero
entries contains $b(b-1)/2\ge b-1$ such pairs. So the rows contain at
least $m-n$ pairs, and so do the columns. Thus $p\ge2(m-n)$, and
\eqref{eq:traces} gives
\begin{equation}\label{eq:tracebound}
\log\Bigl(\frac{D_n}{n^{2n-2}}\Bigr)
\le-m\Bigl(\alpha+\frac{\alpha^2}2\Bigr)-2(m-n)\beta^2 .
\end{equation}
The right-hand side decreases with $m$. At $m=2n-3$ it is equal to
\[
-\frac{(2n-3)(2n-1)}{n^2}-\frac{(2n-3)(2n-1)^2}{2n^4}
-\frac{2(n-3)(n-1)^2}{n^4}
=-4+\frac8n-\frac4n-\frac2n+O(n^{-2}).
\]
This is $-4+2/n+O(n^{-2})$, which proves the upper bound in
\eqref{eq:second}. If $m=2n-2$, the same computation gives
$-4+6/n-4/n-2/n+O(n^{-2})=-4+O(n^{-2})$ for the right-hand side of
\eqref{eq:tracebound}. This is the upper bound in the third assertion.

\emph{The lower bounds.} Let $E_0$ be the matrix of
Lemma~\ref{lem:erdos} for a case of Table~\ref{tab:rows} that applies to
$n$, with $k=2n-c$ zero entries. By Lemma~\ref{lem:qlower},
\begin{equation}\label{eq:lowerk}
\log\Bigl(\frac{D_n}{n^{2n-2}}\Bigr)
>k\log\Bigl(1-\frac2n\Bigr)+\log\Bigl(1+\frac2n\Bigr)
-\frac{k}{(n-2)(n-5)} .
\end{equation}
If $c=3$, then $k=2n-3$. The three terms are $-4+2/n+O(n^{-2})$,
$2/n+O(n^{-2})$ and $-2/n+O(n^{-2})$, and their sum is
$-4+2/n+O(n^{-2})$. This proves the second assertion. If $c=2$, then
$k=2n-2$, the first term is $-4+O(n^{-2})$, and the sum is
$-4+O(n^{-2})$. Since a case with $c\ge2$ applies to every $n$ by
Lemma~\ref{lem:cover}, this proves the lower bound in \eqref{eq:second},
and with it the third assertion.

\emph{The upper limit.} The case $(1,2;3)$ applies to every multiple of
$30$. So the second assertion concerns infinitely many $n$, and the
last assertion follows from it and from \eqref{eq:second}.
\end{proof}

\section{Distinct denominators and permutation orders}\label{sec:counting}
Let
\[
 \calD(N)=\#\bigl\{\lcd(E): E \text{ is an Erd\H{o}s matrix of order at most } N\bigr\}.
\]
Adjoining identity blocks to an Erd\H{o}s matrix gives an Erd\H{o}s matrix
with the same denominator. Hence every denominator that occurs in order
at most $N$ also occurs in order $N$.
In \cite{SinghMorneau}, the bound
$\calD(N)\ge c\sqrt{N/\log(N)}$ was proved for a constant $c>0$ and all
sufficiently large $N$, and the
question of its true growth was raised. We show below that a bound of
this order already holds for $\log\bigl(\calD(N)\bigr)$. The following observation
connects the problem to a classical counting result for symmetric groups.

For $k\ge1$, write $\overline{J}_{k}=J_{k}/k$, where $J_{k}$ is the all-ones matrix.
Every $\overline{J}_{k}$ is Erd\H{o}s, since
$\lVert \overline{J}_{k}\rVert_{\mathrm F}^2=\maxtrace(\overline{J}_{k})=1$, and
$\lcd(\overline{J}_{k})=k$.
For a partition $N=k_1+\cdots+k_s$ into positive
integers, the direct sum
\[
 U(k_1,\ldots,k_s)=\overline{J}_{k_1}\oplus\cdots\oplus \overline{J}_{k_s}
\]
is an Erd\H{o}s matrix of order $N$ with
\begin{equation}\label{eq:partitionlcm}
 \lcd\bigl(U(k_1,\ldots,k_s)\bigr)
 =\operatorname{lcm}(k_1,\ldots,k_s).
\end{equation}

\begin{proposition}[Permutation-order embedding]\label{prop:permorders}
Let $W(N)$ be the number of distinct element orders in the symmetric
group $S_N$, with the convention $W(0)=1$ for the generating function
below. The set of denominators of the matrices
$U(k_1,\ldots,k_s)$, as $k_1+\cdots+k_s=N$ ranges over all
partitions of $N$, coincides exactly with the set of element orders in
$S_N$. In particular,
\begin{equation}\label{eq:Wlower}
 \calD(N)\ge W(N).
\end{equation}
\end{proposition}
\begin{proof}
The cycle lengths of a permutation $\sigma\in S_N$ form a partition
$N=k_1+\cdots+k_s$, and the order of $\sigma$ is
$\operatorname{lcm}(k_1,\ldots,k_s)$. Conversely, every partition of
$N$ is realized by a permutation with those cycle lengths.
Equation~\eqref{eq:partitionlcm} proves the asserted equality of sets,
and hence \eqref{eq:Wlower}.
\end{proof}

\begin{corollary}[Lower bound for distinct denominators]\label{cor:counting}
As $N\to\infty$,
\begin{equation}\label{eq:counting}
 \log\bigl(\calD(N)\bigr)\ge
 \left(\frac{2\pi}{\sqrt6}+o(1)\right)
 \sqrt{\frac{N}{\log(N)}}.
\end{equation}
\end{corollary}
\begin{proof}
By the classical theorem of Erd\H{o}s and Tur\'an
\cite[Theorem~I]{ErdosTuran},
\[
 \log\bigl(W(N)\bigr)=\frac{2\pi}{\sqrt6}\sqrt{\frac{N}{\log(N)}}
 +O\!\left(\frac{\sqrt N\log\bigl(\log(N)\bigr)}{\log(N)}\right).
\]
The error term is $o\Bigl(\sqrt{N/\log(N)}\Bigr)$. The conclusion follows from
Proposition~\ref{prop:permorders}.
\end{proof}

There is also an exact combinatorial description of this subclass.
For an integer $\ell\ge1$, define $\psi(1)=0$ and
$\psi(\ell)=\sum_{p\mid\ell}p^{\nu_p(\ell)}$. A permutation of order $\ell$ exists in
$S_N$ if and only if $\psi(\ell)\le N$. To see sufficiency, use disjoint
cycles of lengths $p^{\nu_p(\ell)}$ and pad with fixed points. For necessity,
assign each maximal prime-power divisor of $\ell$ to a cycle whose
length is divisible by that prime power. These maximal prime powers
belong to distinct primes and are therefore pairwise coprime. The
length of a cycle is divisible by each of the prime powers assigned to
it, hence is at least their product, and a product of integers at least
$2$ is at least their sum. For a cycle to which no prime power is
assigned, the corresponding inequality is immediate. Therefore the sum of the cycle lengths
is at least $\psi(\ell)$. Thus
\begin{equation}\label{eq:orderGF}
 \sum_{N\ge0}W(N)z^N
 =\frac{1}{1-z}\prod_{p\text{ prime}}
  \left(1+\sum_{j\ge1}z^{p^{j}}\right),
\end{equation}
with the product interpreted coefficientwise as a formal power series.
Formula~\eqref{eq:orderGF} counts the denominators in the uniform-block
subclass; it is not a generating function for all Erd\H{o}s-matrix
denominators.

\begin{remark}\label{rem:countingcontext}
The number-theoretic asymptotic in Corollary~\ref{cor:counting} is due
to Erd\H{o}s and Tur\'an. The contribution here is its direct transfer
through Proposition~\ref{prop:permorders} to denominators of
Erd\H{o}s matrices. The estimate is a lower bound only; it does not
determine the optimal growth of $\calD(N)$.
\end{remark}

\section{A stronger counting bound from quadratic denominators}\label{sec:quadcount}
The permutation-order construction uses uniform blocks of order $k$ to
realize denominator $k$. We next give indecomposable matrices realizing
certain denominators of order $n^2$ in dimension $n$. This permits a
larger collection of prime denominators to be combined within a fixed
dimension budget.

\begin{proposition}[An interval of quadratic denominators]
\label{prop:quadraticfamily}
For every $n\ge3$ and $1\le t\le n-1$, put
\[
q=n(n-2)+t,\qquad
\eta_i=\begin{cases}1,&1\le i\le t,\\0,&t<i\le n.\end{cases}
\]
The $n\times n$ matrix $A=A_{n,t}$ with entries
\begin{equation}\label{eq:quadraticmatrix}
A_{ij}=\begin{cases}
0,&i=j\le t,\\[2pt]
\dfrac{n-2+\eta_i+\eta_j}{q},&\text{otherwise}
\end{cases}
\end{equation}
is an indecomposable Erd\H{o}s matrix satisfying
\begin{equation}\label{eq:quadraticlcd}
\lcd(A_{n,t})=q.
\end{equation}
Consequently, for each $k\ge2$, every integer in
$[k^2,k^2+k-1]$ occurs as the least common denominator of an
indecomposable Erd\H{o}s matrix of order $k+1$.
\end{proposition}
\begin{proof}

We apply Proposition~\ref{prop:zeroset} to the set
$F=\{(i,i):1\le i\le t\}$. Its complement is connected. Indeed, since
$t\le n-1$, row $n$ and column $n$ contain no position of $F$, so row
$n$ is joined to every column and column $n$ is joined to every row.

No two positions of $F$ lie on a common line. With the notation of
Lemma~\ref{lem:missing} and Proposition~\ref{prop:zeroset}, this gives
$K_F=(n-2)I_t$, and therefore
\[
d_F=(n-2)^t,\qquad w=(n-2)^{t-1}\ones,\qquad
h_F=n(n-2)^t+t(n-2)^{t-1}=(n-2)^{t-1}q .
\]
Moreover $R_i=(n-2)^{t-1}\eta_i$ and $C_j=(n-2)^{t-1}\eta_j$. Since
$n\ge3$, the coordinates of $w$ and the integers $d_F+R_i+C_j$ are
positive. By Proposition~\ref{prop:zeroset}, $F$ is the zero set of a
unique Erd\H{o}s matrix, and its entries outside $F$ are
\[
\frac{d_F+R_i+C_j}{h_F}=\frac{n-2+\eta_i+\eta_j}{q} .
\]
This is the matrix $A_{n,t}$. It is indecomposable, because its support
graph is connected.

Every entry of $A_{n,t}$ has denominator dividing $q$. The entries at
$(n,n)$ and $(1,n)$ are $(n-2)/q$ and $(n-1)/q$. They differ by $1/q$,
so any integer clearing both fractions is divisible by $q$. This proves
\eqref{eq:quadraticlcd}. Finally, setting $k=n-1$, the values of $q$ as
$1\le t\le n-1$ run through $k^2,k^2+1,\ldots,k^2+k-1$.

\end{proof}

The next theorem uses only the classical distribution of the fractional
parts $\{\sqrt p\}$ as $p$ ranges over the primes. Vinogradov
\cite{Vinogradov1940} proved that, for fixed $0<\alpha<1$ and
$0<\sigma<1$, the number of primes $p\le X$ with $\{p^\alpha\}<\sigma$ is
$\sigma$ times the number of primes up to $X$, up to an error term that
saves a power of $X$. See also \cite[equation~(1)]{ShubinPrimePowers}.
Taking $\alpha=\sigma=\tfrac12$ and using the prime number theorem, we
obtain
\begin{equation}\label{eq:rootprime}
\#\{p\le X:\ p\text{ prime},\ \{\sqrt p\}<\tfrac12\}
=\left(\frac12+o(1)\right)\frac{X}{\log(X)}.
\end{equation}

\begin{theorem}[Improved lower bound for distinct denominators]
\label{thm:improvedcount}
We have
\begin{equation}\label{eq:improvedcount}
\liminf_{N\to\infty}
\frac{\log\bigl(\mathcal{D}(N)\bigr)}{N^{2/3}/\bigl(\log(N)\bigr)^{1/3}}
\ge\frac{3\log(2)}{2^{2/3}}.
\end{equation}
\end{theorem}
\begin{proof}
Let $\mathcal{P}_*$ be the primes $p\ge5$ for which
$\{\sqrt p\}<1/2$. Writing $k=\lfloor\sqrt p\rfloor\ge2$, we have
\[
\{\sqrt p\}<\tfrac12
\quad\Longleftrightarrow\quad
k^2\le p<\left(k+\tfrac12\right)^2=k^2+k+\tfrac14.
\]
Since $p$ is an integer and $k(k+1)$ is composite for $k\ge2$,
this is equivalent to $k^2\le p\le k^2+k-1$.
By Proposition~\ref{prop:quadraticfamily}, each such prime $p$ is
the least common denominator of an indecomposable Erd\H{o}s matrix
$A_p$ of order $n_p=\lfloor\sqrt p\rfloor+1$.

Write $\pi_*(X)=\#\{p\in\mathcal{P}_*:p\le X\}$. Since
$\mathcal P_*$ omits only the prime $2$ from the set counted in
\eqref{eq:rootprime}, we have
\begin{equation}\label{eq:primecount}
\pi_*(X)=\left(\frac12+o(1)\right)\frac{X}{\log(X)}.
\end{equation}
Partial summation then yields
\begin{equation}\label{eq:primecost}
\begin{split}
\operatorname{cost}(X)&:=\sum_{\substack{p\in\mathcal{P}_*\\p\le X}}n_p
=\sum_{\substack{p\in\mathcal{P}_*\\p\le X}}
\bigl(\sqrt p+O(1)\bigr)\\
&=\left(\frac13+o(1)\right)\frac{X^{3/2}}{\log(X)}.
\end{split}
\end{equation}

Indeed, by \eqref{eq:primecount} and
$\int_2^X y^{1/2}/\log(y)\,dy
=(\frac23+o(1))X^{3/2}/\log(X)$, partial summation gives
\[
\begin{aligned}
\sqrt X\,\pi_*(X)-\frac12\int_2^X \pi_*(y)y^{-1/2}\,dy
&=\left(\frac12-\frac14\cdot\frac23+o(1)\right)
\frac{X^{3/2}}{\log(X)}\\
&=\left(\frac13+o(1)\right)\frac{X^{3/2}}{\log(X)}.
\end{aligned}
\]
The $O(1)$ contributions in $n_p=\sqrt p+O(1)$ total
$O(\pi_*(X))=o\bigl(X^{3/2}/\log(X)\bigr)$.

Fix $0<\delta<1$ and put
\[
X_N=\bigl((4-\delta)N\log(N)\bigr)^{2/3},\qquad
\mathcal P_N=\{p\in\mathcal P_*:p\le X_N\}.
\]
As $\log(X_N)\sim\frac23\log(N)$, equation \eqref{eq:primecost}
shows that
\[
\operatorname{cost}(X_N)=\left(2-\frac\delta2+o(1)\right)N\le 2N
\]
for all sufficiently large $N$. For a subset
$\mathcal S\subseteq\mathcal P_N$, let $\operatorname{cost}(\mathcal S)$
be the sum of the orders $n_p$ with $p\in\mathcal S$. A subset and its
complement in $\mathcal P_N$ have total cost
$\operatorname{cost}(X_N)\le2N$. Hence at least one of the two has cost
at most $N$. The subsets of $\mathcal P_N$ form
$2^{\pi_*(X_N)-1}$ complementary pairs, so at least
$2^{\pi_*(X_N)-1}$ subsets have cost at most $N$.

Let $\mathcal S$ be such a subset. If $\mathcal S$ is nonempty, the
direct sum $\bigoplus_{p\in\mathcal S}A_p$ is an Erd\H{o}s matrix of
order at most $N$, and its denominator is
\[
\operatorname{lcm}_{p\in\mathcal S}\lcd(A_p)
=\prod_{p\in\mathcal S}p.
\]
For the empty subset, use the $1\times1$ identity matrix, with
denominator $1$. By unique prime factorization, distinct subsets give
distinct denominators. Consequently,
\[
\mathcal D(N)\ge 2^{\pi_*(X_N)-1}.
\]
By \eqref{eq:primecount},
\[
\pi_*(X_N)=\left(\frac34(4-\delta)^{2/3}+o(1)\right)
\frac{N^{2/3}}{\bigl(\log(N)\bigr)^{1/3}}.
\]
Taking logarithms, dividing by $N^{2/3}/\bigl(\log(N)\bigr)^{1/3}$,
and letting $N\to\infty$ gives a lower limit of at least
$\frac34(4-\delta)^{2/3}\log(2)$. Finally let $\delta\downarrow0$ and
note that $\frac34\cdot4^{2/3}=3/2^{2/3}$. This gives
\eqref{eq:improvedcount}.

\end{proof}

\begin{remark}\label{rem:improvedcountcontext}
The exponent $2/3$ in \eqref{eq:improvedcount} is a lower-bound
exponent, not a determination of the true asymptotic growth of
$\mathcal D(N)$. Theorem~\ref{thm:improvedcount} strengthens
Corollary~\ref{cor:counting} but does not establish a matching upper
bound. Indeed, as noted in Section~\ref{sec:counting}, every denominator
occurring in order at most $N$ also occurs in order $N$.
The denominators counted by $\mathcal D(N)$ are therefore distinct
positive integers not exceeding $D_N$. Hence
$\mathcal D(N)\le D_N$, and Theorem~\ref{thm:main} yields
$\log\bigl(\mathcal D(N)\bigr)\le(2N-2)\log(N)$ for $N\ge8$.
\end{remark}

\section{Concluding remarks}
Theorem~\ref{thm:main} determines $D_n$ and $D_n^{\mathrm{ind}}$
asymptotically. An exact formula for $D_n$ in general remains open.
The constructed matrices have at least $n^2-2n+2$ positive entries and are
indecomposable, so the growth is not produced by combining many
small blocks. The missing-edge identity in
Lemma~\ref{lem:missing} may also be useful for other support-pattern
problems, since it produces an integer multiple of the denominator using only
the zero positions.

Corollary~\ref{cor:counting} transfers the classical Erd\H{o}s--Tur\'an
counting theorem through uniform block sums, while
Theorem~\ref{thm:improvedcount} gives the stronger bound
$\log\bigl(\calD(N)\bigr)=\Omega\Bigl(N^{2/3}/\bigl(\log(N)\bigr)^{1/3}\Bigr)$ by combining
indecomposable matrices with prime denominators. This counting result
uses a separate construction from the dense-support family responsible
for the sharp growth of $D_n$. Determining the actual growth rate of
$\calD(N)$ remains an open problem.

By Theorem~\ref{thm:main},
$D_n=e^{-4}n^{2n-2}\bigl(1+O(1/n)\bigr)$. The matrices used in its proof
satisfy $\lcd(E)=\tau(\Gamma)$, where $\Gamma$ is the support graph. By Corollary~\ref{cor:tau}, when $n\ge22$ every matrix attaining $D_n$
has this property, and it has $2n-3$ or $2n-2$ zero entries. For many
$n$ it has exactly $2n-3$ zero entries, by Remark~\ref{rem:zeros}. We
have not tried to optimize the threshold $22$. We do not know whether a
matrix attaining $D_n$ can have $2n-2$ zero entries in arbitrarily large
orders. Proposition~\ref{prop:second} gives the second term of the
expansion of $D_n$ for the orders to which a case with $c=3$ applies. For
the other orders, this term remains to be determined. The two questions
are related. If matrices attaining $D_n$ with $2n-2$ zero entries occur
in arbitrarily large orders, then by Proposition~\ref{prop:second} the
lower limit of $n\bigl(e^{4}D_n/n^{2n-2}-1\bigr)$ is $0$, while its
upper limit is $2$.


\section*{Funding}
The first author was supported by a Mitacs postdoctoral fellowship.

\section*{Declaration of competing interests}
There are no competing interests to disclose.


\section*{Data availability}
No datasets were generated or analyzed during this work.

\section*{Declaration of generative AI and AI-assisted technologies in the manuscript preparation process}
ChatGPT (OpenAI) was used to assist with drafting and editing the manuscript, exploring mathematical arguments, and carrying out symbolic checks. The authors are responsible for verifying the mathematical arguments and the accuracy of the manuscript's content, as well as approving the final manuscript before submission.

\bibliographystyle{elsarticle-num}
\bibliography{references}

@article{MarcusRee,
  author  = {Marcus, Marvin and Ree, Rimhak},
     TITLE = {Diagonals of doubly stochastic matrices},
   JOURNAL = {Quart. J. Math. Oxford Ser. (2)},
  FJOURNAL = {The Quarterly Journal of Mathematics. Oxford. Second Series},
    VOLUME = {10},
      YEAR = {1959},
     PAGES = {296--302},
      ISSN = {0033-5606,1464-3847},
   MRCLASS = {15.00},
  MRNUMBER = {117243},
MRREVIEWER = {L.\ Mirsky},
       DOI = {10.1093/qmath/10.1.296},
       URL = {https://doi-org.acces.bibl.ulaval.ca/10.1093/qmath/10.1.296},
}

@article{Tripathi,
    AUTHOR = {Tripathi, Raghavendra},
     TITLE = {Some observations on {E}rd{\H{o}}s matrices},
 JOURNAL = {Linear Algebra Appl.},
  FJOURNAL = {Linear Algebra and its Applications},
    VOLUME = {708},
      YEAR = {2025},
     PAGES = {236--251},
      ISSN = {0024-3795,1873-1856},
   MRCLASS = {15A15 (15A45 15B36 15B51)},
  MRNUMBER = {4840450},
MRREVIEWER = {Fr\'ed\'eric\ Morneau-Gu\'erin},
       DOI = {10.1016/j.laa.2024.12.002},
       URL = {https://doi-org.acces.bibl.ulaval.ca/10.1016/j.laa.2024.12.002},
}

@article{BouthatEtAl,
    AUTHOR = {Bouthat, Ludovick and Mashreghi, Javad and Morneau-Gu\'erin,
              Fr\'ed\'eric},
     TITLE = {On a question of {E}rd{\H{o}}s on doubly stochastic matrices},
   JOURNAL = {Linear Multilinear Algebra},
  FJOURNAL = {Linear and Multilinear Algebra},
    VOLUME = {72},
      YEAR = {2024},
    NUMBER = {17},
     PAGES = {2823--2844},
      ISSN = {0308-1087,1563-5139},
   MRCLASS = {15B51 (15A15)},
  MRNUMBER = {4823250},
MRREVIEWER = {Pietro\ Paparella},
       DOI = {10.1080/03081087.2023.2300674},
       URL = {https://doi-org.acces.bibl.ulaval.ca/10.1080/03081087.2023.2300674},
}

@article{KushwahaTripathi,
    AUTHOR = {Kushwaha, Aman and Tripathi, Raghavendra},
     TITLE = {A note on {E}rd{\H{o}}s matrices and {M}arcus-{R}ee inequality},
   JOURNAL = {Linear Algebra Appl.},
  FJOURNAL = {Linear Algebra and its Applications},
    VOLUME = {725},
      YEAR = {2025},
     PAGES = {223--247},
      ISSN = {0024-3795,1873-1856},
   MRCLASS = {15B51 (15A45 15A80)},
  MRNUMBER = {4933788},
       DOI = {10.1016/j.laa.2025.07.012},
       URL = {https://doi-org.acces.bibl.ulaval.ca/10.1016/j.laa.2025.07.012},
}

@article{KarmakarEtAl,
title = {{Characterization of {E}rd{\H{o}}s matrices by their zero entries}},
journal = {Linear Algebra and its Applications},
volume = {739},
pages = {154-169},
year = {2026},
issn = {0024-3795},
doi = {https://doi.org/10.1016/j.laa.2026.03.010},
url = {https://www.sciencedirect.com/science/article/pii/S0024379526001035},
author = {Priyanka Karmakar and Hariram Krishna and Souvik Pal and G. Krishna Teja},
}

@article {BrualdiDahl,
    AUTHOR = {Brualdi, Richard A. and Dahl, Geir},
     TITLE = {Diagonal sums of doubly stochastic matrices},
   JOURNAL = {Linear Multilinear Algebra},
  FJOURNAL = {Linear and Multilinear Algebra},
    VOLUME = {70},
      YEAR = {2022},
    NUMBER = {20},
     PAGES = {4946--4972},
      ISSN = {0308-1087,1563-5139},
   MRCLASS = {15B51 (05C50 15A15)},
  MRNUMBER = {4525200},
MRREVIEWER = {Anna\ A.\ Taranenko},
       DOI = {10.1080/03081087.2021.1901844},
       URL = {https://doi-org.acces.bibl.ulaval.ca/10.1080/03081087.2021.1901844},
}

@article{Morneau, 
title={{A nonnegativity criterion for {E}rd{\H{o}}s matrices}}, 
journal={Bulletin of the Australian Mathematical Society}, author={Fr\'ed\'eric\ Morneau-Gu\'erin}, 
pages={1–11~},
year={2026},
doi={10.1017/S0004972726102056}
}

@article{GongYanLi,
title = {{The number of spanning trees in $K_{m,n}$-complements of bipartite graphs}},
journal = {Discrete Applied Mathematics},
volume = {367},
pages = {40-52},
year = {2025},
issn = {0166-218X},
doi = {https://doi.org/10.1016/j.dam.2025.01.039},
url = {https://www.sciencedirect.com/science/article/pii/S0166218X25000484},
author = {Helin Gong and Xiurong Yan and Anshui Li}
}

@article{SinghMorneau,
title = {{Arithmetic complexity of {E}rd{\H{o}}s matrices}},
journal = {Linear Algebra and its Applications},
volume = {753},
pages = {210-241},
year = {2027},
issn = {0024-3795},
doi = {https://doi.org/10.1016/j.laa.2026.08.031},
url = {https://www.sciencedirect.com/science/article/pii/S0024379526003502},
author = {Sarishti Singh and Frédéric Morneau-Guérin}

}

@book{MasonHandscomb,
  title={Chebyshev Polynomials},
  author={Mason, John C and Handscomb, David C},
  year={2003},
  publisher={Chapman and Hall/CRC}
}

@article{ErdosTuran,
  title={{On some problems of a statistical group-theory. IV}},
  author={Paul Erd{\"o}s and Paul Tur{\'a}n},
  journal={Acta Mathematica Academiae Scientiarum Hungarica},
  year={1968},
  volume={19},
  pages={413-435},
  doi={https://doi.org/10.1007/BF01894517}
}

@article{Vinogradov1940,
  author  = {Vinogradov, I. M.},
  title   = {{A general property of prime numbers distribution}},
  journal = {Rec. Math. [Mat. Sbornik] N.S.},
  volume  = {7(49)},
  number  = {2},
  pages   = {365--372},
  year    = {1940},
  note    = {In Russian},
  url     = {https://www.mathnet.ru/eng/sm5953}
}

@article{ShubinPrimePowers,
  author  = {Shubin, A. V.},
  title   = {Fractional Parts of Noninteger Powers of Primes},
  journal = {Mathematical Notes},
  volume  = {108},
  number  = {3},
  pages   = {394--408},
  year    = {2020},
  doi     = {10.1134/S0001434620090084}
}

\end{document}